\documentclass[pdflatex,sn-mathphys-num]{sn-jnl}% 

\usepackage[shortlabels]{enumitem}        % 

\usepackage{graphicx}%
\usepackage{multirow}%
\usepackage{amsmath,amssymb,amsfonts}%
\usepackage{amsthm}%
\usepackage[title]{appendix}%
\usepackage{xcolor}%
\usepackage{textcomp}%
\usepackage{manyfoot}%
\usepackage{booktabs}%
\usepackage{algorithm}%
\usepackage{algorithmicx}%
\usepackage{algpseudocode}%
\usepackage{listings}%
\usepackage{pgfplots}%                      
\pgfplotsset{compat=1.18}%
\theoremstyle{thmstyleone}%
\newtheorem{theorem}{Theorem}%  meant for continuous numbers

\newtheorem{proposition}[theorem]{Proposition}% 
\newtheorem{lemma}[theorem]{Lemma}% 
\theoremstyle{thmstyletwo}%
\newtheorem{example}[theorem]{Example}%
\newtheorem{remark}[theorem]{Remark}%
\newtheorem{corollary}[theorem]{Corollary}%

\theoremstyle{thmstylethree}%
\newtheorem{definition}[theorem]{Definition}%

\DeclareMathOperator{\dom}{dom}
\DeclareMathOperator*{\argmin}{argmin}
\DeclareMathOperator{\epi}{epi}

\begin{document}

\title[Exact moduli and optimal constants for quasar-convex functions]{Exact moduli and optimal constants for quasar-convex functions}

 \author*[1]{\fnm{John Frank} \sur{Matos Ascona}}\email{john.ascona@uems.br}

\author[2]{\fnm{Danilo Rodrigues} \sur{Souza}}\email{souzadanilo@ufg.br}

\author[3]{\fnm{Jackeline del Carmen} \sur{Huaccha Neyra}}\email{jackeline.neyra@unifesp.br}

\author[4]{\fnm{Lizet} \sur{Santa Cruz Calder\'on}}\email{lizet.calderon@ufms.br}

\affil*[1]{\orgname{State University of Mato Grosso do Sul}, \orgaddress{\city{Dourados}, \postcode{79804-970}, \state{MS}, \country{Brazil}}}

\affil[2]{\orgdiv{Institute of Innovation in Management}, \orgname{Federal University of Goi\'as}, \orgaddress{\city{Cidade Ocidental}, \postcode{72880-590}, \state{GO}, \country{Brazil}}}

\affil[3]{\orgdiv{Institute of Science and Technology}, \orgname{Federal University of S\~ao Paulo}, \orgaddress{\city{S\~ao Jos\'e dos Campos}, \postcode{12247-014}, \state{SP}, \country{Brazil}}}

\affil[4]{\orgname{Federal University of Mato Grosso do Sul}, \orgaddress{\city{Aquidauana}, \postcode{79200-000}, \state{MS}, \country{Brazil}}}


\abstract{In this paper, we determine the largest admissible modulus of strongly quasar-convex and strongly star quasiconvex functions, which we call the exact modulus and on which the linear convergence constants of first-order methods depend. On normed spaces, we characterize both classes by Dini derivatives along the rays to the minimizer, for functions lower semicontinuous only along these rays and with moduli of any sign for quasar-convexity, which yields a formula for the exact modulus and a geometric characterization by sublevel sets. In Banach spaces, the characterization holds with subgradients, and with the Fréchet subdifferential it holds on Asplund spaces. As consequences, we obtain optimal constants for quadratic growth, error bounds and the Polyak--{\L}ojasiewicz inequality, show that the two classes form a single family, and determine the local moduli through the second derivative. Finally, we derive explicit formulas for the exact modulus of polar functions, positively homogeneous functions and compositions of radial functions with linear maps, and obtain it in closed form for the Geman--McClure loss.}


\maketitle

\section{Introduction}\label{sec.intro}

A function $h$ with minimizer $\bar x$ is $(\kappa,\gamma)$-strongly quasar-convex \cite{HinderSidfordSohoni2020,BLY2026,AhookhoshEtAl2026} if, along each segment joining a point $y$ to $\bar x$, it lies below a combination of $h(\bar x)$ and $h(y)$ with a quadratic term of modulus $\gamma$ (Definition \ref{Def.kgFQC}). Quasar-convexity was introduced, under a different name, in the analysis of gradient descent for the identification of linear dynamical systems \cite{hardt2018gradient}. With $\kappa=1$ and $\gamma=0$ we obtain star-convexity \cite{NesterovPolyak2006,lee2016optimizing}, and with $\gamma<0$ the weak quasar-convexity of \cite{KhademiLara2026}. We call the class of these functions the class $\mathcal{B}$, and the class of strongly star quasiconvex functions \cite{KhanhLara2025} the class $\mathcal{A}$ (Definition \ref{Def.FEQC}). 

For these classes, first-order and proximal point methods converge linearly \cite{HinderSidfordSohoni2020,guminov2023accelerated,KhanhLara2025,NTV2026,BritoLaraLiu2025,BLYuan2026PPA,KLA2026}, with constants that depend on $\kappa$ and $\gamma$. Quasar-convexity also appears in machine learning, where it underlies convergence guarantees for stochastic gradient methods \cite{gower2021sgd} and holds, under suitable assumptions, for the training objectives of generalized linear models \cite{WangWibisono2023}. Both classes contain nonconvex functions, but in the class $\mathcal{B}$ with $\gamma\geq0$ and in the class $\mathcal{A}$ with $\gamma>0$ every local minimizer is global, since $h$ is smaller than $h(y)$ at every point of $]y,\bar x]$ whenever $h(y)>h(\bar x)$. Under weak quasar-convexity, there may be local minimizers that are not global, as in \cite[Example 3]{KhademiLara2026}, and the convergence results assume that the initial point lies in a sublevel set with local quadratic growth. In this situation, the smaller the modulus of weak quasar-convexity, the wider the scope of these results, and the smallest such modulus corresponds to the largest admissible value of $\gamma$.

In the works on first-order and proximal point methods cited above, the examples come with admissible pairs $(\kappa,\gamma)$ that suffice for the corresponding convergence analyses. A natural question is to determine, for each $\kappa$, the largest admissible modulus, which we call the exact modulus and denote by $\gamma^*_h(\kappa)$, since the best constants depend on it. For homogeneous functions on closed convex subsets of $\mathbb{R}^n$ with $\gamma\geq0$, this question was settled in \cite[Lemmas 3 and 4]{BritoLaraLiu2025}, and for $\|x\|_p^p$ with $p\in\,]0,1[$ on a ball the optimality of the modulus was established in \cite[Proposition 4.2]{BLY2026}. For the closely related class of strongly quasiconvex functions, whose properties are collected in the survey \cite{grad2025strongly}, first-order characterizations and gradient methods were studied in \cite{lara2025characterizations} and the nonsmooth case in \cite{HadjisavvasLara2026}. The same question was settled for these functions in \cite{MatosAsconaEtAl2026} through a characterization by Dini derivatives with the same modulus, which answers a question of Bao and Nam \cite[Section 5]{BaoNam2026}, together with a formula for the exact modulus of radial functions.

In this paper we determine the exact modulus of the classes $\mathcal{A}$ and $\mathcal{B}$ and use it to obtain optimal constants. For $\gamma\geq0$ and differentiable $h$, the characterizations by the derivative in the direction of the minimizer are known, for the class $\mathcal{B}$ in \cite[Lemma 11]{HinderSidfordSohoni2020} and for the class $\mathcal{A}$ in \cite[Theorem 3.3]{NTV2026} and \cite[Proposition 27]{KhanhLara2025}, and without differentiability the one for the class $\mathcal{A}$ follows from a result of Lassonde \cite[Proposition 1.1]{lassonde2014characterization}. For $h$ locally Lipschitz on $\mathbb{R}^n$, there are characterizations by Clarke subgradients, for $\gamma\geq0$ in \cite[Theorem 31]{AhookhoshEtAl2026} and for $\gamma<0$ in \cite[Proposition 11]{KhademiLara2026}. For quasiconvexity, characterizations by Dini derivatives and subdifferential criteria on Banach spaces were obtained in \cite{GiorgiKomlosi1992} and \cite{AusselCorvellecLassonde1995}, respectively.

Our first contribution is Theorem \ref{thm.radial}, which characterizes the class $\mathcal{B}$ on normed spaces by Dini derivatives in the direction of the minimizer, for functions that are lower semicontinuous only along the segments $[\bar x,y]$ and for $\gamma$ of any sign, thus covering weak quasar-convexity. Dividing $h(x)-h(\bar x)$, minus a suitable multiple of $\|x-\bar x\|^2$, by $\|x-\bar x\|^\kappa$ reduces the characterization of the class $\mathcal{B}$ to the monotonicity along rays that characterizes the class $\mathcal{A}$. For differentiable functions with $\gamma=0$, a differential inequality equivalent to this monotonicity is used in the proof of \cite[Lemma 11]{HinderSidfordSohoni2020}. The same argument yields a geometric characterization by sublevel sets (Theorem \ref{thm.geo}) and, combined with an inequality of Lassonde \cite[(2.2)]{lassonde2014characterization}, a characterization by subgradients on Banach spaces (Theorem \ref{thm.lim}), which for the Fréchet subdifferential holds on Asplund spaces and fails on $\ell^1$ (Corollary \ref{cor.asplund} and Example \ref{ex.l1}).

Our second contribution concerns the exact moduli. Theorem \ref{thm.exato} gives formulas for the exact modulus in both classes, and with them we prove the optimality of the constants for quadratic growth and error bounds, known under differentiability or semicontinuity assumptions \cite{HinderSidfordSohoni2020,AhookhoshEtAl2026,KhanhLara2025,HermantEtAl2024,BLY2026,khademi2026zoo}, and of the Polyak--{\L}ojasiewicz constant (Propositions \ref{prop.qg} and \ref{prop.pl}). Moreover, whenever $h$ belongs to a class $\mathcal{B}(\kappa_1,\gamma_1)$, the product $\kappa\gamma^*_h(\kappa)$ converges as $\kappa\downarrow0$ to a limit $\gamma^*_{\mathcal{A}}$, which is the exact modulus in the class $\mathcal{A}$ when it is nonnegative, so that the two classes form a single family. Theorem \ref{thm.local} shows that, under a condition on the sublevel sets, the local moduli of twice differentiable functions are determined by the second derivative.

Our third contribution gives explicit formulas for the exact modulus of polar functions, positively homogeneous functions and compositions of radial functions with linear maps (Proposition \ref{prop.polar}, Corollary \ref{cor.homog} and Proposition \ref{prop.comprad}). For the Geman--McClure loss, which is not convex, the exact modulus is negative, and on $\mathbb{R}^n$ the smallest modulus of weak quasar-convexity with $\kappa=1$ is half the modulus of weak convexity (Proposition \ref{prop.gm}).

The paper is organized as follows. Section \ref{sec.prelim} collects the definitions, the subdifferentials, a one-dimensional lemma and the characterization of the class $\mathcal{A}$. Section \ref{sec.radial} contains the characterizations by Dini derivatives, the geometric characterization, the characterization by subgradients and the global optimality criterion. Section \ref{sec.modulos} deals with the formula for the exact modulus, the optimal constants, the dependence on $\kappa$ and the local moduli. Section \ref{sec.polar} reduces the exact modulus to a problem in one variable for polar functions and for compositions of radial functions with linear maps, gives an explicit formula for positively homogeneous functions, and applies these results to the Geman--McClure loss. Section \ref{sec.conclusions} presents the conclusions.

\section{Preliminaries}\label{sec.prelim}
Throughout the paper, $X$ is a real normed space, $\overline{\mathbb{R}}:=\mathbb{R}\cup\{+\infty\}$ and $h:X\to\overline{\mathbb{R}}$ is a proper function, with $\dom h:=\{x\in X:\ h(x)<+\infty\}$ and $\epi h:=\{(x,\tau)\in X\times\mathbb{R}:\ h(x)\leq\tau\}$. For $z\in X$ and $r>0$, we denote by $B(z,r):=\{x\in X:\ \|x-z\|<r\}$ the open ball with center $z$ and radius $r$. We consider the problem \[ \min_{x\in X}h(x), \] whose set of solutions is written $\argmin h$. For $\bar{x},y\in X$ and $\varepsilon\in[0,1]$, we write $y_\varepsilon:=y+\varepsilon(\bar{x}-y)$, so that $\|y_\varepsilon-\bar{x}\|=(1-\varepsilon)\|y-\bar{x}\|$.

\begin{definition}[{\cite[Definition 4]{KhanhLara2025}}]\label{Def.FEQC}
Let $\bar x\in\argmin h$ and $\gamma\geq0$. The function $h$ is strongly star quasiconvex with modulus $\gamma$ with respect to $\bar x$ if, for all $y\in\dom h$ and $\lambda\in[0,1]$,
\begin{equation}\label{eq.FEQC}
h(\lambda\bar x+(1-\lambda)y)\leq h(y)-\lambda(1-\lambda)\frac{\gamma}{2}\|y-\bar x\|^2 .
\end{equation}
In this case we also say that $h$ belongs to the class $\mathcal{A}(\gamma)$ with respect to $\bar x$, and we write class $\mathcal{A}$ when the modulus need not be specified. For $\gamma=0$, inequality \eqref{eq.FEQC} says that $h$ is star quasiconvex with respect to $\bar x$.
\end{definition}

\begin{definition}\label{Def.kgFQC}
Let $\bar x\in\argmin h$, $\kappa\in\,]0,1]$ and $\gamma\in\mathbb{R}$. The function $h$ belongs to the class $\mathcal{B}(\kappa,\gamma)$ with respect to $\bar x$ if, for all $y\in\dom h$ and $\lambda\in[0,1]$,
\begin{equation}\label{eq.kgFQC}
h(\lambda\bar{x}+(1-\lambda)y)\leq\kappa\lambda h(\bar x)+(1-\kappa\lambda)h(y)-\lambda\Big(1-\frac{\lambda}{2-\kappa}\Big)\frac{\kappa\gamma}{2}\|y-\bar x\|^2 .
\end{equation}
We write class $\mathcal{B}$ when the parameters need not be specified. For $\gamma\geq0$ we say that $h$ is $(\kappa,\gamma)$-strongly quasar-convex, and for $\gamma\leq0$ that $h$ is $(-\gamma,\kappa)$-weakly quasar-convex with respect to $\bar x$. For $\gamma=0$ the two names coincide, and we say that $h$ is $\kappa$-quasar-convex.
\end{definition}

\begin{remark}\label{rem.Def.kgFQC}
For $\gamma\geq0$ and $X=\mathbb{R}^n$, inequality \eqref{eq.kgFQC} comes from \cite[Lemma 11]{HinderSidfordSohoni2020} in the differentiable case, and it was adopted as a definition in \cite[Definition 3]{AhookhoshEtAl2026} and \cite[Definition 2.1]{BLY2026}. For $\gamma\leq0$ it is the weak quasar-convexity of \cite[Definition 2]{KhademiLara2026}, where the exponent in $]0,1]$ is our $\kappa$ and the modulus $\rho\geq0$ is our $-\gamma$. The class $\mathcal{B}(\kappa,\gamma)$ allows us to state the strong and weak cases in a single result, as in Theorems \ref{thm.radial} and \ref{thm.geo}. Since the right-hand sides of \eqref{eq.FEQC} and \eqref{eq.kgFQC} are nonincreasing in $\gamma$, we have $\mathcal{A}(\gamma)\subseteq\mathcal{A}(\gamma')$ for $0\leq\gamma'\leq\gamma$ and $\mathcal{B}(\kappa,\gamma)\subseteq\mathcal{B}(\kappa,\gamma')$ for $\gamma'\leq\gamma$, and the best constants come from the largest admissible $\gamma$, the exact modulus of Theorem \ref{thm.exato}.
\end{remark}

\begin{definition}\label{def.dini}
Let $\bar x\in X$ and $y\in\dom h$. The lower and upper Dini derivatives of $h$ at $y$ in the direction $\bar x-y$ are
\[
h'_-(y;\bar x-y):=\liminf_{\varepsilon\downarrow0}\frac{h(y_\varepsilon)-h(y)}{\varepsilon}\qquad\text{and}\qquad
h'_+(y;\bar x-y):=\limsup_{\varepsilon\downarrow0}\frac{h(y_\varepsilon)-h(y)}{\varepsilon}.
\]
\end{definition}

\begin{definition}\label{def.radial}
Let $\bar x\in X$. The function $h$ is radially lower semicontinuous (radially lsc) with respect to $\bar x$ if $t\mapsto h(\bar x+t(y-\bar x))$ is lower semicontinuous on $[0,1]$ for all $y\in\dom h$.
\end{definition}

\begin{remark}\label{rem.sci}
In Definition \ref{def.radial} the condition is required only for $y\in\dom h$, whereas in \cite[Section 2, p. 810]{CrespiRoccaSchrage2015} it is required for all $y\in X$. Every lower semicontinuous function is radially lsc with respect to any $\bar x\in X$, and Example \ref{ex.sci} shows that the converse is false.
\end{remark}

The following lemma is a consequence of \cite[Proposition 1.1]{lassonde2014characterization}, applied in $X=\mathbb{R}$ with $C=[s,1]$, $\bar x=s$ and the function equal to $\psi$ on $[s,1]$ and to $+\infty$ elsewhere, and we give a direct proof. When $\psi$ is continuous and finite, it also follows from \cite[Lemma 2.1]{MatosAsconaEtAl2026}, applied to $\tau\mapsto-\psi(1-\tau)$ on $[0,1-s]$ with $m=0$.

\begin{lemma}[One-dimensional criterion]\label{lem.1D}
Let $\psi:\,]0,1]\to\overline{\mathbb{R}}$ be lower semicontinuous, with $\psi(1)<+\infty$. Suppose that, for every $t\in\,]0,1]$ with $\psi(t)<+\infty$,
\begin{equation}\label{eq.1D}
\liminf_{\delta\downarrow 0}\frac{\psi(t-\delta)-\psi(t)}{\delta}\leq 0 .
\end{equation}
Then, $\psi(s)\leq\psi(1)$ for all $s\in\,]0,1]$.
\end{lemma}
\begin{proof}
Suppose that $\psi(s)>\psi(1)$ for some $s\in\,]0,1[$. Let
\[
m:=\begin{cases}\dfrac{\psi(s)-\psi(1)}{2(1-s)} & \text{if } \psi(s)<+\infty,\\[6pt] 1 & \text{if } \psi(s)=+\infty,\end{cases}
\]
and $\varphi(t):=\psi(t)+mt$ for $t\in[s,1]$. The function $\varphi$ is lower semicontinuous on the compact set $[s,1]$ with $\varphi(1)<+\infty$. Hence $\varphi$ attains its minimum at some $t^*\in[s,1]$. Since $\varphi(s)-\varphi(1)=\psi(s)-\psi(1)-m(1-s)>0$, we have $t^*\in\,]s,1]$. Moreover, $\psi(t^*)<+\infty$, because $\varphi(t^*)\leq\varphi(1)<+\infty$. For $0<\delta<t^*-s$, the minimality of $t^*$ gives $\varphi(t^*-\delta)\geq\varphi(t^*)$, which is equivalent to
\[
m\leq\frac{\psi(t^*-\delta)-\psi(t^*)}{\delta}.
\]
Taking the lower limit as $\delta\downarrow0$ and using \eqref{eq.1D} at $t^*$, we obtain $m\leq0$, which contradicts $m>0$.
\end{proof}

For $\kappa\in[0,1]$ and $\sigma\in\mathbb{R}$ we consider the condition
\begin{equation}\label{eq.dini}
h'_\pm(y;\bar x-y)\leq-\kappa\big(h(y)-h(\bar x)\big)-\frac{\sigma}{2}\|y-\bar x\|^2\qquad\text{for all } y\in\dom h,
\end{equation}
where $h'_\pm$ stands for either the upper Dini derivative $h'_+$ or the lower one $h'_-$. For the class $\mathcal{A}$, the characterization by \eqref{eq.dini} with $\kappa=0$ and $\sigma=\gamma$ is known in the differentiable case, in the form $\langle\nabla h(y),y-\bar x\rangle\geq\frac{\gamma}{2}\|y-\bar x\|^2$ \cite[Proposition 27]{KhanhLara2025} and \cite[Theorem 3.3]{NTV2026}, where the latter calls the class $\mathcal{A}$ strong quasar-convexity, and for $h$ locally Lipschitz on $\mathbb{R}^n$ with Clarke subgradients \cite[Lemma 5.2]{BLYuan2026PPA}, a result attributed there to Khanh and Lara. Without differentiability, the characterization follows from \cite[Proposition 1.1]{lassonde2014characterization} applied to $h-\frac{\gamma}{4}\|\cdot-\bar x\|^2$ along each segment. The following proposition records this characterization with Dini derivatives, and its proof uses Lemma \ref{lem.1D}.

\begin{proposition}[Characterization of the class $\mathcal{A}$]\label{prop.A}
Let $h:X\to\overline{\mathbb{R}}$ be proper and radially lsc with respect to $\bar x\in\dom h$, and let $\gamma\geq0$. The following statements are equivalent.
\begin{enumerate}[(a)]
\item $\bar x\in\argmin h$ and $h$ is strongly star quasiconvex with modulus $\gamma$ with respect to $\bar x$.
\item Condition \eqref{eq.dini} holds with $h'_+$, $\kappa=0$ and $\sigma=\gamma$.
\item Condition \eqref{eq.dini} holds with $h'_-$, $\kappa=0$ and $\sigma=\gamma$.
\end{enumerate}
\end{proposition}
\begin{proof}
(a)$\Rightarrow$(b). Let $y\in\dom h$. By \eqref{eq.FEQC} with $\lambda=\varepsilon\in\,]0,1]$, we have
\[
\frac{h(y_\varepsilon)-h(y)}{\varepsilon}\leq-(1-\varepsilon)\frac{\gamma}{2}\|y-\bar x\|^2 ,
\]
and taking the upper limit as $\varepsilon\downarrow0$ gives \eqref{eq.dini} with $h'_+$, $\kappa=0$ and $\sigma=\gamma$.

(b)$\Rightarrow$(c). This is immediate because $h'_-\leq h'_+$.

(c)$\Rightarrow$(a). For $y=\bar x$ both sides of \eqref{eq.FEQC} coincide. Fix $y\in\dom h\setminus\{\bar x\}$ and set $d:=y-\bar x$ and $D:=\|d\|>0$. For $t\in\,]0,1]$, let
\[
\psi(t):=h(\bar x+td)-\frac{\gamma}{4}\,t^2D^2 .
\]
The function $\psi$ is lower semicontinuous because $h$ is radially lsc with respect to $\bar x$, and $\psi(1)<+\infty$ because $y\in\dom h$. For $t\in\,]0,1]$ with $\psi(t)<+\infty$, $\delta\in\,]0,t[$ and $\varepsilon:=\frac{\delta}{t}$, we write $u:=\bar x+td$, so that $u_\varepsilon=\bar x+(t-\delta)d$ and $\|u-\bar x\|=tD$. Then
\[
\frac{\psi(t-\delta)-\psi(t)}{\delta}=\frac{1}{t}\,\frac{h(u_\varepsilon)-h(u)}{\varepsilon}+\frac{\gamma}{4}D^2(2t-\delta),
\]
and condition (c) at $u$, which gives $h'_-(u;\bar x-u)\leq-\frac{\gamma}{2}t^2D^2$, implies
\[
\liminf_{\delta\downarrow0}\frac{\psi(t-\delta)-\psi(t)}{\delta}=\frac{1}{t}\,h'_-(u;\bar x-u)+\frac{\gamma}{2}\,tD^2\leq0 .
\]
By Lemma \ref{lem.1D}, we have $\psi(t)\leq\psi(1)$ for all $t\in\,]0,1]$, which is equivalent to
\begin{equation}\label{eq.A16}
h(\bar x+td)\leq h(y)-\frac{\gamma}{4}(1-t^2)D^2 .
\end{equation}
Since $t\mapsto h(\bar x+td)$ is lower semicontinuous at $t=0$, letting $t\downarrow0$ in \eqref{eq.A16} we obtain 
\[h(\bar x)\leq h(y)-\frac{\gamma}{4}D^2\leq h(y).\] As $y$ is arbitrary, $\bar x\in\argmin h$ and \eqref{eq.FEQC} holds with $\lambda=1$. For $\lambda\in[0,1[$, let $t:=1-\lambda$, so that $\bar x+td=\lambda\bar x+(1-\lambda)y$ and $t(1-t)=\lambda(1-\lambda)$. Since $\gamma\geq0$ and
\[
\frac{1-t^2}{4}-\frac{t(1-t)}{2}=\frac{(1-t)^2}{4}\geq0 ,
\]
inequality \eqref{eq.A16} implies
\[
h(\lambda\bar x+(1-\lambda)y)\leq h(y)-\frac{\gamma}{2}\,t(1-t)D^2=h(y)-\lambda(1-\lambda)\frac{\gamma}{2}\|y-\bar x\|^2 ,
\]
which is \eqref{eq.FEQC}.
\end{proof}

Inequality \eqref{eq.A16} appears in \cite[Corollary 16]{KhanhLara2025}, whose converse is proved there for continuous $h$, with analogues in \cite[Theorems 4 and 6]{HadjisavvasLara2026}.

When $X$ is a Banach space, we denote by $X^*$ its dual and by $\|\cdot\|_*$ the dual norm. For $h$ proper and lower semicontinuous, $y\in\dom h$ and $d\in X$, the generalized directional derivative of $h$ at $y$ in the direction $d$ \cite{Rockafellar1980} is
\[
h^\uparrow(y;d):=\sup_{\delta>0}\ \limsup_{\substack{x\to y,\ h(x)\to h(y)\\ t\downarrow0}}\ \inf_{\|d'-d\|\leq\delta}\frac{h(x+td')-h(x)}{t}.
\]
For $y\in\dom h$, the Clarke subdifferential \cite{Clarke1990} of $h$ at $y$ is
\[
\partial^Ch(y):=\{v\in X^*:\ \langle v,d\rangle\leq h^\uparrow(y;d)\ \text{for all } d\in X\}.
\]
The convex subdifferential of $h$ at $y$ is given by
\[
\partial_{\mathrm{cx}}h(y):=\{v\in X^*:\  h(y)+\langle v,z-y\rangle \leq h(z) \ \text{for all } z\in X\}.
\]
The Fréchet subdifferential of $h$ at $y$ is
\[
\hat\partial h(y):=\Big\{v\in X^*:\ 0\leq  \liminf_{z\to y,\ z\neq y}\frac{h(z)-h(y)-\langle v,z-y\rangle}{\|z-y\|} \Big\},
\]
and the limiting subdifferential of $h$ at $y$ \cite{Mordukhovich2006} is
\[
\partial^Lh(y):=\big\{v\in X^*:\ v_k\xrightarrow{w^*}v \text{ with } v_k\in\hat\partial h(y_k),\ y_k\to y \text{ and } h(y_k)\to h(y)\big\}.
\]
For $y\notin\dom h$, we set these four subdifferentials to be empty. A Banach space $X$ is an Asplund space if every convex continuous function on an open convex subset of $X$ is Fréchet differentiable on a dense subset of it. Every reflexive Banach space is an Asplund space, in particular $\mathbb{R}^n$ and every Hilbert space, whereas $\ell^1$ is not \cite{Mordukhovich2006}. By a subdifferential we mean any operator $\partial$ in the sense of \cite[Section 2]{lassonde2014characterization}. For such an operator we have $\partial_{\mathrm{cx}}h(y)\subseteq\partial h(y)\subseteq\partial^Ch(y)$, and examples are the Clarke and Ioffe subdifferentials on every Banach space and the limiting subdifferential on $\mathbb{R}^n$. For $\varepsilon>0$, let
\[
\breve\partial_\varepsilon h(y):=\{w\in\partial h(z):\ z\in X,\ \|z-y\|\leq\varepsilon,\ |h(z)-h(y)|\leq\varepsilon,\ \langle w,z-y\rangle\leq\varepsilon\}.
\]
By \cite[(2.2)]{lassonde2014characterization}, these sets are nonempty and, for every $\bar x\in X$,
\begin{equation}\label{eq.lass}
h'_-(y;\bar x-y)\leq\inf_{\varepsilon>0}\ \sup_{w\in\breve\partial_\varepsilon h(y)}\langle w,\bar x-y\rangle .
\end{equation}

\section{Characterizations by Dini derivatives and by subgradients}\label{sec.radial}

In this section we characterize the class $\mathcal{B}(\kappa,\gamma)$, with $\gamma$ of any sign, by Dini derivatives and by subgradients with the same modulus, and we derive a global optimality criterion.
\begin{theorem}[Characterization by Dini derivatives]\label{thm.radial}
Let $h:X\to\overline{\mathbb{R}}$ be proper, let $\bar x\in\argmin h$ be such that $h$ is radially lsc with respect to $\bar x$, and let $\kappa\in\,]0,1]$ and $\gamma\in\mathbb{R}$. The following statements are equivalent.
\begin{enumerate}[(a)]
\item $h$ belongs to the class $\mathcal{B}(\kappa,\gamma)$ with respect to $\bar x$.
\item Condition \eqref{eq.dini} holds with $h'_+$ and $\sigma=\kappa\gamma$.
\item Condition \eqref{eq.dini} holds with $h'_-$ and $\sigma=\kappa\gamma$.
\end{enumerate}
\end{theorem}
\begin{proof}
(a)$\Rightarrow$(b). Let $y\in\dom h$. By \eqref{eq.kgFQC} with $\lambda=\varepsilon\in\,]0,1]$, we have
\[
\frac{h(y_\varepsilon)-h(y)}{\varepsilon}\leq-\kappa\big(h(y)-h(\bar x)\big)-\Big(1-\frac{\varepsilon}{2-\kappa}\Big)\frac{\kappa\gamma}{2}\|y-\bar x\|^2 ,
\]
and taking the upper limit as $\varepsilon\downarrow0$ gives \eqref{eq.dini} with $h'_+$ and $\sigma=\kappa\gamma$.

(b)$\Rightarrow$(c). This is immediate, since $h'_-\leq h'_+$.

(c)$\Rightarrow$(a). For $y=\bar x$ both sides of \eqref{eq.kgFQC} coincide. Fix $y\in\dom h\setminus\{\bar x\}$ and set $d:=y-\bar x$, $D:=\|d\|>0$, $\Delta:=h(y)-h(\bar x)$, $\Delta_s:=h(\bar x+sd)-h(\bar x)$ for $s\in\,]0,1]$ and $\bar c:=\frac{\kappa\gamma}{2(2-\kappa)}$, so that $(2-\kappa)\bar c=\frac{\kappa\gamma}{2}$. Since $\bar x\in\argmin h$, we have $0\leq\Delta$ and $0\leq\Delta_s$. For $x\neq\bar x$ and $t\in\,]0,1]$, let
\[
G(x):=\frac{h(x)-h(\bar x)}{\|x-\bar x\|^{\kappa}}-\bar c\|x-\bar x\|^{2-\kappa}
\qquad\text{and}\qquad
\psi(t):=G(\bar x+td).
\]
For $t\in\,]0,1]$ with $\psi(t)<+\infty$, $\delta\in\,]0,t[$ and $\varepsilon:=\frac{\delta}{t}$, we write $u:=\bar x+td$ and $r:=tD$, so that $u_\varepsilon=\bar x+(t-\delta)d$, $\|u-\bar x\|=r$ and $\|u_\varepsilon-\bar x\|=(1-\varepsilon)r$. Since $h$ is radially lsc with respect to $\bar x$, the function $t\mapsto h(\bar x+td)-h(\bar x)$ is nonnegative and lower semicontinuous, and as $t\mapsto(tD)^{-\kappa}$ is continuous and positive, $\psi$ is lower semicontinuous. Moreover, $\psi(1)=G(y)<+\infty$, because $y\in\dom h$. By the definition of $G$,
\begin{multline*}
G(u_\varepsilon)-G(u)=r^{-\kappa}\Big[(1-\varepsilon)^{-\kappa}\big(h(u_\varepsilon)-h(u)\big)+\big((1-\varepsilon)^{-\kappa}-1\big)\big(h(u)-h(\bar x)\big)\Big]\\
-\bar c\,r^{2-\kappa}\big((1-\varepsilon)^{2-\kappa}-1\big).
\end{multline*}
Since
\[
\lim_{\varepsilon\downarrow0}\frac{(1-\varepsilon)^{-\kappa}-1}{\varepsilon}=\kappa
\qquad\text{and}\qquad
\lim_{\varepsilon\downarrow0}\frac{(1-\varepsilon)^{2-\kappa}-1}{\varepsilon}=-(2-\kappa),
\]
dividing by $\varepsilon$ and taking the lower limit as $\varepsilon\downarrow0$, we obtain
\[
\liminf_{\varepsilon\downarrow0}\frac{G(u_\varepsilon)-G(u)}{\varepsilon}=r^{-\kappa}\Big[h'_-(u;\bar x-u)+\kappa\big(h(u)-h(\bar x)\big)\Big]+\frac{\kappa\gamma}{2}\,r^{2-\kappa}.
\]
Condition (c) at $u$ gives
\[h'_-(u;\bar x-u)+\kappa\big(h(u)-h(\bar x)\big)\leq-\frac{\kappa\gamma}{2}r^2.\]
Hence
\begin{equation}\label{eq.Gder}
\liminf_{\delta\downarrow0}\frac{\psi(t-\delta)-\psi(t)}{\delta}=\frac{1}{t}\,\liminf_{\varepsilon\downarrow0}\frac{G(u_\varepsilon)-G(u)}{\varepsilon}\leq0 ,
\end{equation}
because $\psi(t-\delta)=G(u_\varepsilon)$ and $\delta=t\varepsilon$. By Lemma \ref{lem.1D}, for all $s\in\,]0,1]$,
\begin{equation}\label{eq.Gmon}
G(\bar x+sd)\leq G(y),
\end{equation}
and in particular $\bar x+sd\in\dom h$. As $0\leq\Delta_s$, inequality \eqref{eq.Gmon} implies
\[
-\bar c(sD)^{2-\kappa}\leq G(\bar x+sd)\leq G(y).
\]
Letting $s\downarrow0$, we get $0\leq G(y)$, which is equivalent to $\bar cD^2\leq\Delta$. Multiplying \eqref{eq.Gmon} by $(sD)^{\kappa}$, we obtain
\[
\Delta_s\leq s^\kappa\big(\Delta-\bar cD^2\big)+\bar cD^2s^2 .
\]
For $\lambda\in[0,1[$, let $s:=1-\lambda$, so that $\bar x+sd=\lambda\bar x+(1-\lambda)y$. The concavity of $\tau\mapsto\tau^\kappa$ implies $s^\kappa\leq1-\kappa\lambda$. Since $\bar cD^2\leq\Delta$ and $1-\kappa\lambda-(1-\lambda)^2=\lambda(2-\kappa-\lambda)$, it follows that
\[
\Delta_s\leq(1-\kappa\lambda)\Delta-\bar cD^2\big(1-\kappa\lambda-(1-\lambda)^2\big)=(1-\kappa\lambda)\Delta-\lambda\Big(1-\frac{\lambda}{2-\kappa}\Big)\frac{\kappa\gamma}{2}D^2 ,
\]
which is \eqref{eq.kgFQC}. For $\lambda=1$, inequality \eqref{eq.kgFQC} is equivalent to $0\leq(1-\kappa)\big(\Delta-\bar cD^2\big)$, which holds because $\bar cD^2\leq\Delta$. Thus \eqref{eq.kgFQC} holds for all $y\in\dom h$ and $\lambda\in[0,1]$, and $h$ belongs to the class $\mathcal{B}(\kappa,\gamma)$ with respect to $\bar x$.
\end{proof}

\begin{remark}\label{rem.radial}
For $\gamma\geq0$ and $h$ differentiable on $\mathbb{R}^n$, the equivalence (a)$\Leftrightarrow$(b) is \cite[Lemma 11]{HinderSidfordSohoni2020}. In the case $\gamma=0$, for $y\in\dom h$, the proof of that lemma starts from the inequality
\[
\varphi(t)\leq\frac{t}{\kappa}\,\varphi'(t),\qquad \varphi(t):=h(\bar x+t(y-\bar x))-h(\bar x),
\]
which is equivalent to $\big(t^{-\kappa}\varphi(t)\big)'\geq0$, that is, to the differentiable version of condition (c) of Theorem \ref{thm.geo} with $\gamma=0$, and it obtains the case $\gamma>0$ by applying this to the function $x\mapsto h(x)-\bar c\|x-\bar x\|^2$, which appears in the definition of $G$. Theorems \ref{thm.radial} and \ref{thm.geo} extend this monotonicity to the nonsmooth case, to functions that are only radially lsc on normed spaces and to $\gamma$ of any sign, and they add the form with the power $s^\kappa$ for $\gamma\neq0$ and the geometric forms (d) and (e) of Theorem \ref{thm.geo}.
\end{remark}

For $\kappa\in\,]0,1]$, $\gamma\in\mathbb{R}$ and $x\in X$, let
\[
\bar c:=\frac{\kappa\gamma}{2(2-\kappa)}\qquad\text{and}\qquad \hat h(x):=h(x)-h(\bar x)-\bar c\|x-\bar x\|^2 ,
\]
and for $t\in\mathbb{R}$ let $\hat S_t:=\{x\in X:\ \hat h(x)\leq t\}$. With $s=1-\lambda$, the identity
\[
\lambda\Big(1-\frac{\lambda}{2-\kappa}\Big)\frac{\kappa\gamma}{2}+\bar c(1-\lambda)^2=\bar c(1-\kappa\lambda)
\]
shows that \eqref{eq.kgFQC} is equivalent to
\begin{equation}\label{eq.tan}
\hat h(\bar x+s(y-\bar x))\leq\big(1-\kappa(1-s)\big)\,\hat h(y)
\end{equation}
for all $y\in\dom h$ and $s\in[0,1]$. The factor $1-\kappa(1-s)$ is given by the tangent line to $s\mapsto s^\kappa$ at $s=1$, and $s^\kappa\leq1-\kappa(1-s)$ by concavity. Under the assumptions of Theorem \ref{thm.radial}, the proof of that theorem gives $0\leq\hat h$ whenever \eqref{eq.kgFQC} holds. The next theorem shows that the tangent line can then be replaced by the power $s^\kappa$ itself, which yields a stronger inequality and a geometric meaning in terms of sublevel sets and epigraphs.

\begin{theorem}[Geometric characterization]\label{thm.geo}
Let $h:X\to\overline{\mathbb{R}}$ be proper and radially lsc with respect to $\bar x\in\argmin h$, let $\kappa\in\,]0,1]$ and $\gamma\in\mathbb{R}$, and let $\bar c$, $\hat h$ and $\hat S_t$ be as above. The following statements are equivalent.
\begin{enumerate}[(a)]
\item $h$ belongs to the class $\mathcal{B}(\kappa,\gamma)$ with respect to $\bar x$.
\item For all $y\in\dom h$ and $s\in[0,1]$,
\begin{equation}\label{eq.geo}
\hat h(\bar x+s(y-\bar x))\leq s^\kappa\,\hat h(y).
\end{equation}
\item For each $y\in\dom h\setminus\{\bar x\}$, the function $r\mapsto r^{-\kappa}\,\hat h(\bar x+r(y-\bar x))$ is nondecreasing on $]0,1]$.
\item For all $t\in\mathbb{R}$ and $s\in\,]0,1]$, we have $\bar x+s(\hat S_t-\bar x)\subseteq\hat S_{s^\kappa t}$.
\item For each $s\in\,]0,1]$, the map $(x,\tau)\mapsto\big(\bar x+s(x-\bar x),s^\kappa\tau\big)$ sends $\epi\hat h$ into itself.
\end{enumerate}
\end{theorem}
\begin{proof}
Let $G$ be as in the proof of Theorem \ref{thm.radial}, and for $y\in\dom h\setminus\{\bar x\}$ set $d:=y-\bar x$ and $D:=\|d\|>0$. For all $x\neq\bar x$ we have
\[
G(x)=\frac{\hat h(x)}{\|x-\bar x\|^{\kappa}},
\]
so that \eqref{eq.Gmon} is equivalent to \eqref{eq.geo} with $s\in\,]0,1]$. At $s=0$ and at $y=\bar x$ both sides of \eqref{eq.geo} vanish, since $\hat h(\bar x)=0$ and $\kappa>0$.

(a)$\Rightarrow$(b). By Theorem \ref{thm.radial}, condition (c) of that theorem holds, and the proof of (c)$\Rightarrow$(a) gives \eqref{eq.Gmon} for all $y\in\dom h\setminus\{\bar x\}$, which is \eqref{eq.geo}.

(b)$\Rightarrow$(c). Let $y\in\dom h\setminus\{\bar x\}$ and $0<r<r'\leq1$. If $\bar x+r'd\notin\dom h$, then $\hat h(\bar x+r'd)=+\infty$ and there is nothing to prove. Otherwise, applying \eqref{eq.geo} to $\bar x+r'd$ in place of $y$, with $s:=\frac{r}{r'}$, we obtain
\[
\hat h(\bar x+rd)\leq\Big(\frac{r}{r'}\Big)^{\kappa}\hat h(\bar x+r'd),
\]
and dividing by $r^\kappa$ yields the monotonicity in (c).

(c)$\Rightarrow$(d). Let $t\in\mathbb{R}$, $s\in\,]0,1]$ and $x\in\hat S_t$. If $x=\bar x$, then $0=\hat h(\bar x)\leq t$, so that $\hat h(\bar x)\leq s^\kappa t$. If $x\neq\bar x$, then $x\in\dom h$, and comparing the values of the function in (c), with $y=x$, at $r=s$ and at $r=1$, we obtain
\[
\hat h(\bar x+s(x-\bar x))\leq s^\kappa\,\hat h(x)\leq s^\kappa t .
\]
Hence $\bar x+s(x-\bar x)\in\hat S_{s^\kappa t}$.

(d)$\Rightarrow$(e). We have $\epi\hat h=\{(x,\tau)\in X\times\mathbb{R}:\ x\in\hat S_\tau\}$. For $(x,\tau)\in\epi\hat h$, condition (d) with $t=\tau$ gives $\bar x+s(x-\bar x)\in\hat S_{s^\kappa\tau}$, which means that $\big(\bar x+s(x-\bar x),s^\kappa\tau\big)\in\epi\hat h$.

(e)$\Rightarrow$(a). For $y=\bar x$ both sides of \eqref{eq.tan} vanish. Let $y\in\dom h\setminus\{\bar x\}$ and $s\in\,]0,1]$. Since $(y,\hat h(y))\in\epi\hat h$, condition (e) gives
\[
\hat h(\bar x+sd)\leq s^\kappa\,\hat h(y).
\]
As $\bar x\in\argmin h$, we have $-\bar cs^2D^2\leq\hat h(\bar x+sd)$, and dividing by $s^\kappa$ we obtain, for all $s\in\,]0,1]$,
\[
-\bar c\,s^{2-\kappa}D^2\leq\hat h(y).
\]
Letting $s\downarrow0$, we conclude that $0\leq\hat h(y)$. Since $s^\kappa\leq1-\kappa(1-s)$ by the concavity of $s\mapsto s^\kappa$, for all $s\in[0,1]$
\[
\hat h(\bar x+sd)\leq s^\kappa\,\hat h(y)\leq\big(1-\kappa(1-s)\big)\,\hat h(y),
\]
which is \eqref{eq.tan}. Hence \eqref{eq.kgFQC} holds, and $h$ belongs to the class $\mathcal{B}(\kappa,\gamma)$ with respect to $\bar x$.
\end{proof}

\begin{remark}\label{rem.geo}
\begin{enumerate}[(i)]
\item The proof of Theorem \ref{thm.geo} uses radial lower semicontinuity only in the implication (a)$\Rightarrow$(b). Without this assumption, statements (b)--(e) remain equivalent to each other and imply (a).
\item With $\gamma=0$ we have $\bar c=0$, $\hat h=h-h(\bar x)$ and
\[
\hat S_t=S_t:=\{x\in X:\ h(x)-h(\bar x)\leq t\}.
\]
For $\kappa=1$, condition (e) of Theorem \ref{thm.geo} says that, for all $(x,\tau)\in\epi h$ and $s\in\,]0,1]$,
\[
(1-s)\big(\bar x,h(\bar x)\big)+s\,(x,\tau)\in\epi h,
\]
so that the epigraph of $h$ is star-shaped with respect to $(\bar x,h(\bar x))$, which characterizes star-convexity \cite[Proposition 10]{KhanhLara2025}. For $\kappa=0$, a value not covered by the theorem, the inclusion in condition (d) reduces, for all $t\in\mathbb{R}$ and $s\in\,]0,1]$, to
\[
\bar x+s(S_t-\bar x)\subseteq S_t ,
\]
which says that the sublevel sets are star-shaped with respect to $\bar x$ and characterizes star quasiconvexity \cite[Theorem 9]{KhanhLara2025}. For $\kappa\in\,]0,1]$, condition (d) implies this inclusion, as in \cite[Remark 11(a)]{KhanhLara2025}, because $S_t=\emptyset$ if $t<0$ and $S_{s^\kappa t}\subseteq S_t$ if $t\geq0$. Moreover, (d) quantifies how much the sublevel sets shrink toward $\bar x$, since for $t\geq0$
\[
\bar x+s(S_t-\bar x)\subseteq S_{s^\kappa t}\subseteq S_t .
\]
\end{enumerate}
\end{remark}
Combined with inequality \eqref{eq.lass} from \cite[(2.2)]{lassonde2014characterization}, the characterizations by Dini derivatives lead to characterizations by subgradients on Banach spaces, without Lipschitz continuity. The following lemma makes this transition and does not assume that $\bar x$ is a minimizer.
\begin{lemma}[From subgradients to Dini derivatives]\label{lem.transf}
Let $X$ be a Banach space, $h:X\to\overline{\mathbb{R}}$ proper and lower semicontinuous, $\partial$ a subdifferential, $\bar x\in\dom h$, $\kappa\in[0,1]$ and $\sigma\in\mathbb{R}$. If
\begin{equation}\label{eq.sub}
\langle v,y-\bar x\rangle\geq\kappa\big(h(y)-h(\bar x)\big)+\frac{\sigma}{2}\|y-\bar x\|^2\qquad\text{for all } y\in\dom h \text{ and } v\in\partial h(y),
\end{equation}
then \eqref{eq.dini} holds with $h'_-$.
\end{lemma}
\begin{proof}
Let $y\in\dom h$. For $z\in\dom h$, let
\[
\phi(z):=-\kappa\big(h(z)-h(\bar x)\big)-\frac{\sigma}{2}\|z-\bar x\|^2 .
\]
Since
\[
|\phi(z)-\phi(y)|\leq\kappa\,|h(z)-h(y)|+\frac{|\sigma|}{2}\,\big|\|z-\bar x\|^2-\|y-\bar x\|^2\big| ,
\]
given $\eta>0$ there exists $\varepsilon_0>0$ such that $\phi(z)\leq\phi(y)+\eta$ whenever $\|z-y\|\leq\varepsilon_0$ and $|h(z)-h(y)|\leq\varepsilon_0$. Let $\varepsilon\in\,]0,\varepsilon_0]$ and $w\in\breve\partial_\varepsilon h(y)$. By the definition of $\breve\partial_\varepsilon h(y)$, there exists $z\in X$ with $w\in\partial h(z)$, $\|z-y\|\leq\varepsilon$, $|h(z)-h(y)|\leq\varepsilon$ and $\langle w,z-y\rangle\leq\varepsilon$. Then $h(z)$ is finite, and \eqref{eq.sub} at $z$ with $v=w$ gives
\[
\langle w,\bar x-y\rangle=\langle w,\bar x-z\rangle+\langle w,z-y\rangle\leq\phi(z)+\varepsilon\leq\phi(y)+\eta+\varepsilon .
\]
Hence, by \eqref{eq.lass}, we have
\[h'_-(y;\bar x-y)\leq\phi(y)+\eta+\varepsilon.\]
Letting $\varepsilon\downarrow0$ and then $\eta\downarrow0$, we obtain 
\[h'_-(y;\bar x-y)\leq\phi(y),\]
which is \eqref{eq.dini} at $y$.
\end{proof}

The following theorem characterizes the class $\mathcal{B}$ by subgradients on Banach spaces, for functions that are only lower semicontinuous and for $\gamma$ of any sign. On $\mathbb{R}^n$, for $h$ locally Lipschitz on a convex domain and the Clarke subdifferential, this characterization is given in \cite[Theorem 31]{AhookhoshEtAl2026} for $\gamma\geq0$ and in \cite[Proposition 11]{KhademiLara2026} for $\gamma<0$, and the implication from (a) to (c) with the limiting subdifferential and $\gamma>0$ is \cite[Lemma 3.13]{BLY2026}.

\begin{theorem}[Characterization by subgradients]\label{thm.lim}
Let $X$ be a Banach space, $h:X\to\overline{\mathbb{R}}$ proper and lower semicontinuous, $\bar x\in\argmin h$, $\partial$ a subdifferential, $\kappa\in\,]0,1]$ and $\gamma\in\mathbb{R}$. The following statements are equivalent.
\begin{enumerate}[(a)]
\item $h$ belongs to the class $\mathcal{B}(\kappa,\gamma)$ with respect to $\bar x$.
\item For all $y\in\dom h$,
\[
h^\uparrow(y;\bar x-y)\leq-\kappa\big(h(y)-h(\bar x)\big)-\frac{\kappa\gamma}{2}\|y-\bar x\|^2 .
\]
\item Condition \eqref{eq.sub} holds with $\sigma=\kappa\gamma$.
\end{enumerate}
\end{theorem}
\begin{proof}
(a)$\Rightarrow$(b). Let $y\in\dom h$, $d:=\bar x-y$ and $\delta>0$. For $x\in\dom h$ with $\|x-y\|\leq\delta$ and $t\in\,]0,1[$, the vector $d':=\bar x-x$ satisfies $\|d'-d\|=\|x-y\|\leq\delta$, and \eqref{eq.kgFQC} at the point $x$ with $\lambda=t$ gives
\[
\frac{h(x+td')-h(x)}{t}\leq-\kappa\big(h(x)-h(\bar x)\big)-\Big(1-\frac{t}{2-\kappa}\Big)\frac{\kappa\gamma}{2}\|x-\bar x\|^2 .
\]
Hence the infimum over $d'$ in the definition of $h^\uparrow(y;d)$ is bounded above by the right-hand side, which tends to $-\kappa\big(h(y)-h(\bar x)\big)-\frac{\kappa\gamma}{2}\|y-\bar x\|^2$ as $x\to y$, $h(x)\to h(y)$ and $t\downarrow0$. Since $\delta>0$ is arbitrary, (b) holds.

(b)$\Rightarrow$(c). For $y\in\dom h$ and $v\in\partial h(y)\subseteq\partial^Ch(y)$, we have
\[
\langle v,\bar x-y\rangle\leq h^\uparrow(y;\bar x-y)\leq-\kappa\big(h(y)-h(\bar x)\big)-\frac{\kappa\gamma}{2}\|y-\bar x\|^2 ,
\]
which is \eqref{eq.sub} with $\sigma=\kappa\gamma$.

(c)$\Rightarrow$(a). By Lemma \ref{lem.transf}, condition \eqref{eq.dini} holds with $h'_-$ and $\sigma=\kappa\gamma$, which is condition (c) of Theorem \ref{thm.radial}. Since $h$ is lower semicontinuous, it is radially lsc with respect to $\bar x$, and that theorem gives (a).
\end{proof}

For the class $\mathcal{A}$, the proof of Theorem \ref{thm.lim}, with \eqref{eq.FEQC} in place of \eqref{eq.kgFQC}, $\kappa=0$ in Lemma \ref{lem.transf} and Proposition \ref{prop.A} in place of Theorem \ref{thm.radial}, gives the following result, without assuming that $\bar x$ is a minimizer, since the subgradient condition implies $\bar x\in\argmin h$.

\begin{corollary}[Class $\mathcal{A}$ by subgradients]\label{cor.limA}
Let $X$, $h$ and $\partial$ be as in Theorem \ref{thm.lim}, $\bar x\in\dom h$ and $\gamma\geq0$. The following statements are equivalent.
\begin{enumerate}[(a)]
\item $\bar x\in\argmin h$ and $h$ is strongly star quasiconvex with modulus $\gamma$ with respect to $\bar x$.
\item $h^\uparrow(y;\bar x-y)\leq-\frac{\gamma}{2}\|y-\bar x\|^2$ for all $y\in\dom h$.
\item Condition \eqref{eq.sub} holds with $\kappa=0$ and $\sigma=\gamma$.
\end{enumerate}
\end{corollary}

\begin{remark}\label{rem.lim}
\begin{enumerate}[(i)]
\item If $h$ is locally Lipschitz and $\partial=\partial^C$, the implication (c)$\Rightarrow$(a) of Theorem \ref{thm.lim} does not require Lemma \ref{lem.transf}, because $h'_-(y;\bar x-y)$ is bounded above by the maximum of $\langle v,\bar x-y\rangle$ over $\partial^Ch(y)$, as in the proof of \cite[Theorem 3.2]{MatosAsconaEtAl2026}. Lemma \ref{lem.transf} allows us to treat functions that are not locally Lipschitz and subdifferentials smaller than $\partial^C$, such as the limiting subdifferential on Asplund spaces, for which condition (c) is a weaker assumption.
\item With $\partial=\partial^C$, Corollary \ref{cor.limA} extends \cite[Lemma 5.2]{BLYuan2026PPA} to lower semicontinuous functions on Banach spaces. In this case condition (c) says that $\partial^Ch$ is strongly quasar-monotone at $\bar x$ with modulus $\frac{\gamma}{2}$, in the sense of condition (A2) of \cite{NTV2026} applied to all elements of $\partial^Ch(y)$, and for $h$ differentiable on an open subset of a Hilbert space this characterization is \cite[Theorem 3.3]{NTV2026}.
\end{enumerate}
\end{remark}

Theorem \ref{thm.lim} does not apply directly to the Fréchet subdifferential, which does not satisfy the separation principle of \cite[Section 2]{lassonde2014characterization}. This principle requires $0\in\partial f(\bar x)+\partial\varphi(\bar x)$ whenever $\varphi$ is convex and Lipschitz and $f+\varphi$ has a local minimum at $\bar x$. In $X=\mathbb{R}$, with $f(t):=-|t|$ and $\varphi(t):=2|t|$, the sum $(f+\varphi)(t)=|t|$ has a minimum at $t=0$, but $\hat\partial f(0)=\emptyset$. The following corollary shows that the Fréchet subdifferential nevertheless characterizes the class $\mathcal{B}$ on every Asplund space, in particular on $\mathbb{R}^n$.

\begin{corollary}[Fréchet subdifferential on Asplund spaces]\label{cor.asplund}
Let $X$ be an Asplund space, $h:X\to\overline{\mathbb{R}}$ proper and lower semicontinuous, $\bar x\in\argmin h$, $\kappa\in\,]0,1]$ and $\gamma\in\mathbb{R}$. Then $h$ belongs to the class $\mathcal{B}(\kappa,\gamma)$ with respect to $\bar x$ if and only if \eqref{eq.sub} holds with $\sigma=\kappa\gamma$ and $\hat\partial$ in place of $\partial$. The same holds with $\partial^L$ in place of $\hat\partial$ and, for $\gamma\geq0$, for the class $\mathcal{A}$ as in Corollary \ref{cor.limA}.
\end{corollary}
\begin{proof}
On $X$, the Fréchet subdifferential satisfies the approximate minimization rule and the closed unit ball of $X^*$ is weak$^*$ sequentially compact. These two properties imply that $\partial^L$ satisfies the separation principle \cite[Theorem 9.9 and Proposition 5.3]{Ioffe2012}. Since we also have $\partial_{\mathrm{cx}}h\subseteq\partial^Lh\subseteq\partial^Ch$ \cite{Mordukhovich2006} and $\partial^L(h-x^*)=\partial^Lh-x^*$ for all $x^*\in X^*$, the operator $\partial^L$ is a subdifferential in the sense of \cite[Section 2]{lassonde2014characterization}. Hence Theorem \ref{thm.lim} holds with $\partial=\partial^L$.

Since $\hat\partial h\subseteq\partial^Lh$, condition \eqref{eq.sub} with $\partial^L$ implies the same condition with $\hat\partial$. Conversely, if $v\in\partial^Lh(y)$ is the weak$^*$ limit of $v_k\in\hat\partial h(y_k)$, with $y_k\to y$ and $h(y_k)\to h(y)$, the boundedness of $(v_k)$ gives $\langle v_k,y_k-\bar x\rangle\to\langle v,y-\bar x\rangle$, and \eqref{eq.sub} passes to the limit. Thus condition \eqref{eq.sub} holds with $\hat\partial$ if and only if it holds with $\partial^L$, and Theorem \ref{thm.lim} completes the proof. For the class $\mathcal{A}$, it suffices to use Corollary \ref{cor.limA}.
\end{proof}

The following example shows that the assumption on the space in Corollary \ref{cor.asplund} cannot be removed, even for Lipschitz functions.

\begin{example}[Failure of the Fréchet characterization in $\ell^1$]\label{ex.l1}
Let $X=\ell^1$, which is not an Asplund space, $\rho(x):=\|x\|_1$, $\theta(r):=\min\{r,\frac{1}{r}\}$ for $r>0$, $\theta(0):=0$ and $h:=\theta\circ\rho$. The function $h$ is $1$-Lipschitz, since $\theta$ and $\rho$ are, $h\geq0=h(0)$ and
\[
\langle v,y\rangle\geq h(y)\qquad\text{for all } y\in X \text{ and } v\in\hat\partial h(y).
\]
Thus, condition (c) of Theorem \ref{thm.lim} holds with $\hat\partial$ in place of $\partial$, $\bar x=0$, $\gamma=0$ and any $\kappa\in\,]0,1]$, and condition (c) of Corollary \ref{cor.limA} holds with $\gamma=0$. However, $h$ is neither $\kappa$-quasar-convex with respect to $0$ for any $\kappa\in\,]0,1]$ nor star quasiconvex with respect to $0$.

We first prove the inequality above. For $y\neq0$ with $\rho(y)<1$ we have $h((1-t)y)=(1-t)h(y)$ for $t\in[0,1]$. If $v\in\hat\partial h(y)$, the definition of the Fréchet subdifferential gives
\[
0\leq\liminf_{t\downarrow0}\frac{h((1-t)y)-h(y)+t\langle v,y\rangle}{t\|y\|_1}=\frac{\langle v,y\rangle-h(y)}{\|y\|_1},
\]
which implies $h(y)\leq\langle v,y\rangle$. At $y=0$ the inequality is immediate. In the case $\rho(y)\geq1$, we show by contradiction that $\hat\partial h(y)=\emptyset$, so that there is nothing to verify. Let $c:=\rho(y)$ and $g(r):=\frac{1}{r}$ for $r>0$, and suppose that there exists $v\in\hat\partial h(y)$. Since $h\leq g\circ\rho$ on $X\setminus\{0\}$ and $h(y)=g(c)$, we have, for $z\neq0$,
\[ h(z)-h(y)\leq (g\circ\rho)(z)-(g\circ\rho)(y).\]
Hence $v\in\hat\partial(g\circ\rho)(y)$. By the definition of the Fréchet subdifferential, for each $\eta>0$ we have
\[-\eta\|z-y\|_1 \leq g(\rho(z))-g(c)-\langle v,z-y\rangle\]
for all $z$ sufficiently close to $y$. Adding this inequality at $z=y+u$ and at $z=y-u$, the terms $\langle v,u\rangle$ cancel and we obtain, for all $u$ with $\|u\|_1$ small,
\begin{equation}\label{eq.l1a}
-2\eta\|u\|_1\leq g(\rho(y+u))+g(\rho(y-u))-2g(c) .
\end{equation}
By Taylor's formula, there exists $M>0$ such that
\[
g(r)\leq g(c)-\frac{r-c}{c^2}+M(r-c)^2, \qquad \text{for } |r-c|\leq\frac{c}{2}.
\]
Since $|\rho(y\pm u)-c|\leq\|u\|_1$, for $\|u\|_1\leq\frac{c}{2}$ it follows that
\[
g(\rho(y+u))+g(\rho(y-u))-2g(c)\leq-\frac{\rho(y+u)+\rho(y-u)-2c}{c^2}+2M\|u\|_1^2 .
\]
Let $\tau>0$. Since the coordinates $y_n$ of $y$ tend to zero, there exists $n$ with $|y_n|\leq\frac{\tau}{2}$, and for $u:=\tau e_n$ we have $\|u\|_1=\tau$ and
\[
\tau\leq2\tau-2|y_n|=|y_n+\tau|+|y_n-\tau|-2|y_n|=\rho(y+u)+\rho(y-u)-2c .
\]
Together with \eqref{eq.l1a}, this gives
\[
-2\eta\tau\leq-\frac{\tau}{c^2}+2M\tau^2, \qquad \text{for all small } \tau>0,
\]
which is false when $\eta<\frac{1}{2c^2}$. This contradiction shows that $\hat\partial h(y)=\emptyset$.

For the second claim, let $y\in X$ with $\rho(y)=2$ and $\lambda=\frac{1}{2}$. Then $h\big(\tfrac{1}{2}y\big)=1>\frac{1}{2}=h(y)$, whereas the right-hand sides of \eqref{eq.kgFQC} and \eqref{eq.FEQC} with $\gamma=0$ are at most $h(y)$. Hence \eqref{eq.kgFQC} and \eqref{eq.FEQC} fail at this point.
\end{example}
For $\gamma\geq0$, the following theorem dispenses with the assumption $\bar x\in\argmin h$ in Theorem \ref{thm.radial}. It suffices that \eqref{eq.crit} holds, which is the case in particular when $\bar x$ is a local minimizer along each ray. For quasar-convex functions and strongly star quasiconvex functions, every local minimizer is global \cite[Proposition 20(a)]{AhookhoshEtAl2026}, \cite[Proposition 19(a)]{KhanhLara2025}, with the class defined in terms of a known minimizer. Here $\bar x$ is only a point at which the Dini condition or the subgradient condition holds, and the theorem characterizes when it is a global minimizer.

\begin{theorem}[Global optimality criterion]\label{thm.crit}
Let $h:X\to\overline{\mathbb{R}}$ be proper and radially lsc with respect to $\bar x\in\dom h$, let $\kappa\in\,]0,1]$ and $\gamma\geq0$, and suppose that \eqref{eq.dini} holds with $h'_-$ and $\sigma=\kappa\gamma$. The following statements are equivalent.
\begin{enumerate}[(a)]
\item $\bar x\in\argmin h$.
\item For each $y\in\dom h$ there exists $\varepsilon>0$ such that $h(\bar x+s(y-\bar x))\geq h(\bar x)$ for all $s\in[0,\varepsilon]$.
\item For all $y\in\dom h$,
\begin{equation}\label{eq.crit}
\liminf_{s\downarrow0}\frac{h(\bar x+s(y-\bar x))-h(\bar x)}{s^\kappa}\geq0 .
\end{equation}
\item $h$ belongs to the class $\mathcal{B}(\kappa,\gamma)$ with respect to $\bar x$.
\end{enumerate}
\end{theorem}
\begin{proof}
(a)$\Rightarrow$(b). If $\bar x\in\argmin h$, the inequality in (b) holds for all $s\in[0,1]$.

(b)$\Rightarrow$(c). Given $y\in\dom h$, the quotient in \eqref{eq.crit} is nonnegative for $s\in\,]0,\varepsilon]$, so its lower limit as $s\downarrow0$ is nonnegative.

(c)$\Rightarrow$(d). Fix $y\in\dom h\setminus\{\bar x\}$ and let $d$, $D$, $\bar c$, $G$ and $\psi$ be as in the proof of Theorem \ref{thm.radial}. The function $t\mapsto h(\bar x+td)-h(\bar x)$ is lower semicontinuous, with values in $\overline{\mathbb{R}}$, and $t\mapsto(tD)^{-\kappa}$ is continuous and positive, so $\psi$ is lower semicontinuous. Moreover, $\psi(1)=G(y)<+\infty$, since $y\in\dom h$. For $t\in\,]0,1]$ with $\psi(t)<+\infty$, the computation leading to \eqref{eq.Gder} uses only that $h(\bar x+td)$ is finite, and \eqref{eq.dini} at $u=\bar x+td$ implies \eqref{eq.1D} for $\psi$. By Lemma \ref{lem.1D}, \eqref{eq.Gmon} holds for all $s\in\,]0,1]$, and together with \eqref{eq.crit} we obtain
\begin{align*}
0&\leq\frac{1}{D^\kappa}\liminf_{s\downarrow0}\frac{h(\bar x+sd)-h(\bar x)}{s^\kappa}-\lim_{s\downarrow0}\bar c(sD)^{2-\kappa}\\
&\leq\liminf_{s\downarrow0}G(\bar x+sd)\leq G(y)=\frac{h(y)-h(\bar x)-\bar cD^2}{D^\kappa} .
\end{align*}
Since $\gamma\geq0$, it follows that
\[
0\leq\bar cD^2\leq h(y)-h(\bar x) .
\]
As $y\in\dom h\setminus\{\bar x\}$ is arbitrary, we have $\bar x\in\argmin h$. Then $h$ satisfies the assumptions of Theorem \ref{thm.radial}, whose condition (c) is \eqref{eq.dini} with $h'_-$ and $\sigma=\kappa\gamma$, and that theorem gives (d).

(d)$\Rightarrow$(a). This follows from Definition \ref{Def.kgFQC}, which assumes $\bar x\in\argmin h$.
\end{proof}

\begin{remark}\label{rem.crit}
Theorem \ref{thm.crit} remains valid when $X$ is a Banach space, $h$ is lower semicontinuous and \eqref{eq.sub} holds with $\sigma=\kappa\gamma$ for a subdifferential $\partial$. Indeed, in this case Lemma \ref{lem.transf}, which does not assume $\bar x\in\argmin h$, implies \eqref{eq.dini} with $h'_-$ and $\sigma=\kappa\gamma$, and $h$ is radially lsc with respect to $\bar x$ because it is lower semicontinuous. Thus a condition with Clarke subgradients, or with the limiting subdifferential on Asplund spaces, together with \eqref{eq.crit}, implies the global optimality of $\bar x$.
\end{remark}

The following example shows that the exponent $\kappa$ in condition (c) of Theorem \ref{thm.crit} is optimal.

\begin{example}[Optimality of the exponent in the criterion]\label{ex.crit}
Let $X\neq\{0\}$, $\kappa\in\,]0,1]$, $a>0$, $\gamma\geq0$, $\bar c:=\frac{\kappa\gamma}{2(2-\kappa)}$ and
\[
h(x):=-a\|x-\bar x\|^\kappa+\bar c\|x-\bar x\|^2 ,
\]
so that $h(\bar x)=0$. The function $h$ is continuous, satisfies \eqref{eq.dini} with equality, with $h'_-$ and $\sigma=\kappa\gamma$, and satisfies \eqref{eq.crit} with $s^\kappa$ replaced by $s^{\kappa'}$ for every $\kappa'<\kappa$. However, $\bar x$ is not a minimizer, since $h(x)<0$ for $x\neq\bar x$ near $\bar x$.
\end{example}

\section{Exact moduli and optimal constants in the classes \texorpdfstring{$\mathcal{A}$ and $\mathcal{B}$}{A and B}}\label{sec.modulos}

For $\bar x\in\dom h$ and $\kappa\in\,]0,1]$, let
\[
\gamma^*_h(\kappa):=\inf_{y\in\dom h\setminus\{\bar x\}}\frac{2\big(-h'_-(y;\bar x-y)-\kappa(h(y)-h(\bar x))\big)}{\kappa\|y-\bar x\|^2}
\]
and
\[
\gamma^*_{\mathcal{A}}:=\inf_{y\in\dom h\setminus\{\bar x\}}\frac{-2h'_-(y;\bar x-y)}{\|y-\bar x\|^2},
\]
with the quotients in $\mathbb{R}\cup\{\pm\infty\}$, which are well defined since $h(y)$ is finite, and with the convention $\inf\emptyset=+\infty$. Since condition (c) of Theorem \ref{thm.radial} and condition (c) of Proposition \ref{prop.A} are affine in $\gamma$ at each point, the admissible moduli form the interval $\{\gamma\in\mathbb{R}:\ \gamma\leq\gamma^*_h(\kappa)\}$ in the class $\mathcal{B}$ and the interval $\{\gamma\in[0,+\infty[\,:\ \gamma\leq\gamma^*_{\mathcal{A}}\}$ in the class $\mathcal{A}$. The first one is empty if $\gamma^*_h(\kappa)=-\infty$, and the second one is empty if $\gamma^*_{\mathcal{A}}<0$.  When these intervals are nonempty, the following theorem shows that $\gamma^*_h(\kappa)$ and $\gamma^*_{\mathcal{A}}$ are the exact moduli of $h$ in the classes $\mathcal{B}$ and $\mathcal{A}$, without differentiability or Lipschitz continuity, and from them we derive optimal constants for quadratic growth, error bounds, the Polyak--{\L}ojasiewicz inequality and the inclusions between the two classes.

\begin{theorem}[Exact moduli]\label{thm.exato}
Let $h:X\to\overline{\mathbb{R}}$ be proper and radially lsc with respect to $\bar x\in\dom h$.
\begin{enumerate}[(a)]
\item If $\bar x\in\argmin h$, $\kappa\in\,]0,1]$ and $\gamma\in\mathbb{R}$, then $h$ belongs to the class $\mathcal{B}(\kappa,\gamma)$ with respect to $\bar x$ if and only if $\gamma\leq\gamma^*_h(\kappa)$.
\item If $\gamma\geq0$, then $h$ belongs to the class $\mathcal{A}(\gamma)$ with respect to $\bar x$ if and only if $\gamma\leq\gamma^*_{\mathcal{A}}$. In particular, the inequality $\gamma\leq\gamma^*_{\mathcal{A}}$ implies $\bar x\in\argmin h$.
\end{enumerate}
\end{theorem}
\begin{proof}
In both items, inequality \eqref{eq.dini} is trivial at $y=\bar x$, and for $y\in\dom h\setminus\{\bar x\}$ we have $\|y-\bar x\|>0$.

(a) By Theorem \ref{thm.radial}, $h$ belongs to the class $\mathcal{B}(\kappa,\gamma)$ with respect to $\bar x$ if and only if \eqref{eq.dini} holds with $h'_-$ and $\sigma=\kappa\gamma$. For $y\in\dom h\setminus\{\bar x\}$, dividing by $\frac{\kappa}{2}\|y-\bar x\|^2$, we see that the inequality at $y$ is equivalent to
\[
\gamma\leq\frac{2\big(-h'_-(y;\bar x-y)-\kappa(h(y)-h(\bar x))\big)}{\kappa\|y-\bar x\|^2}.
\]
This condition holds for all $y\in\dom h\setminus\{\bar x\}$ if and only if $\gamma\leq\gamma^*_h(\kappa)$, which proves (a).

(b) The argument is the same as in (a), with Proposition \ref{prop.A} in place of Theorem \ref{thm.radial}, that is, with \eqref{eq.dini} for $h'_-$, $\kappa=0$ and $\sigma=\gamma$, and dividing by $\frac{1}{2}\|y-\bar x\|^2$. Since the class $\mathcal{A}(\gamma)$ requires $\bar x\in\argmin h$, the inequality $\gamma\leq\gamma^*_{\mathcal{A}}$ implies $\bar x\in\argmin h$.
\end{proof}

The following example applies Theorem \ref{thm.exato} to a function that is not lower semicontinuous.
\begin{example}\label{ex.sci}
In $X=\mathbb{R}^2$ with the Euclidean norm, let $e_1:=(1,0)$, $\bar x:=0$,
\[
C:=\{x\in\mathbb{R}^2:\ \|x\|\leq1\}\setminus\Big\{(t,0)\in\mathbb{R}^2:\ \frac{1}{2}<t\leq1\Big\}
\]
and
\[
h(x):=\begin{cases}\|x\|^2, & x\in C,\\ \|x\|^2+1, & x\notin C.\end{cases}
\]
Let $\varrho(e_1):=\frac{1}{2}$ and $\varrho(u):=1$ for $\|u\|=1$ with $u\neq e_1$. For $y\neq0$ and $u:=\frac{y}{\|y\|}$, we have $y\in C$ if and only if $\|y\|\leq\varrho(u)$, and
\[
h(ty)=\begin{cases}t^2\|y\|^2, & t\|y\|\leq\varrho(u),\\ t^2\|y\|^2+1, & t\|y\|>\varrho(u).\end{cases}
\]
Hence $h$ is radially lsc with respect to $0$. However, $h$ is not lower semicontinuous at $p:=\frac{3}{4}e_1$, since $p\notin C$ and $h(p)=\frac{25}{16}$, whereas $\frac{3}{4}u\in C$ and $h(\frac{3}{4}u)=\frac{9}{16}$ for every $u\neq e_1$ with $\|u\|=1$, and $\frac{3}{4}u\to p$ as $u\to e_1$.

Since $\|y_\varepsilon\|=(1-\varepsilon)\|y\|$, the points $y_\varepsilon$ lie in $C$ when $y\in C$, and outside $C$ when $y\notin C$ and $\varepsilon>0$ is small. In both cases
\[
h'_-(y;-y)=-2\|y\|^2, \qquad y\neq0.
\]
By Theorem \ref{thm.exato}(b), we have $\gamma^*_{\mathcal{A}}=4$. For $\kappa\in\,]0,1]$, the quotient that defines $\gamma^*_h(\kappa)$ is
\[
\frac{2\big(2\|y\|^2-\kappa h(y)\big)}{\kappa\|y\|^2}=\begin{cases}\dfrac{2(2-\kappa)}{\kappa}, & y\in C\setminus\{0\},\\[8pt] \dfrac{2(2-\kappa)}{\kappa}-\dfrac{2}{\|y\|^2}, & y\notin C.\end{cases}
\]
Since $\|y\|>\frac{1}{2}$ outside $C$, with $\|y\|$ arbitrarily close to $\frac{1}{2}$ along $e_1$, Theorem \ref{thm.exato}(a) gives
\[
\gamma^*_h(\kappa)=\frac{2(2-\kappa)}{\kappa}-8 .
\]
Thus $\gamma^*_h(\kappa)>0$ for $\kappa<\frac{2}{5}$, $\gamma^*_h(\frac{2}{5})=0$ and $\gamma^*_h(\kappa)<0$ for $\kappa>\frac{2}{5}$. By Theorem \ref{thm.exato}(a), $h$ is strongly quasar-convex for $\kappa<\frac{2}{5}$, and for $\kappa>\frac{2}{5}$ it is only weakly quasar-convex, with smallest modulus $\rho=8-\frac{2(2-\kappa)}{\kappa}$.
\end{example}

Quadratic growth and error bounds underpin linear convergence without strong convexity \cite{drusvyatskiy2018error,NecoaraNesterovGlineur2019}. The constants in the following proposition and corollary were known on $\mathbb{R}^n$ for $h$ differentiable, locally Lipschitz or lower semicontinuous \cite[Corollary 1]{HinderSidfordSohoni2020}, \cite[Corollary 32 and Fact 12(a)]{AhookhoshEtAl2026}, \cite[Lemma 4]{HermantEtAl2024}, \cite[Lemma 3.13]{BLY2026}, and for the class $\mathcal{A}$ in \cite[Proposition 17]{KhanhLara2025}. Here they hold for every proper $h$ on normed spaces, with the Dini derivative in place of the gradient, and Remark \ref{rem.qg} shows that they are optimal.

\begin{proposition}[Quadratic growth]\label{prop.qg}
Let $h:X\to\overline{\mathbb{R}}$ be proper and $\bar x\in\argmin h$.
\begin{enumerate}[(a)]
\item Let $\kappa\in\,]0,1]$ and $\gamma>0$. If $h$ belongs to the class $\mathcal{B}(\kappa,\gamma)$ with respect to $\bar x$, then for all $y\in\dom h$
\begin{equation}\label{eq.qg1}
\frac{\kappa\gamma}{2(2-\kappa)}\|y-\bar x\|^2\leq h(y)-h(\bar x)
\qquad\text{and}\qquad
\frac{\kappa\gamma}{2-\kappa}\|y-\bar x\|^2\leq-h'_-(y;\bar x-y) .
\end{equation}
If, in addition, $h$ is Gâteaux differentiable at $y$, with derivative $\nabla h(y)\in X^*$, then
\begin{equation}\label{eq.qg2}
\frac{\kappa\gamma}{2-\kappa}\|y-\bar x\|^2\leq\langle \nabla h(y),y-\bar x\rangle
\qquad\text{and}\qquad
\|y-\bar x\|\leq\frac{2-\kappa}{\kappa\gamma}\|\nabla h(y)\|_* .
\end{equation}
\item Let $\gamma>0$. If $h$ belongs to the class $\mathcal{A}(\gamma)$ with respect to $\bar x$, then for all $y\in\dom h$
\[
\frac{\gamma}{4}\|y-\bar x\|^2\leq h(y)-h(\bar x) .
\]
\end{enumerate}
\end{proposition}
\begin{proof}
Fix $y\in\dom h$ and set $d:=y-\bar x$, $D:=\|d\|$ and $\Delta:=h(y)-h(\bar x)$. In item (a), let also $\bar c:=\frac{\kappa\gamma}{2(2-\kappa)}$.

(a) For $\lambda\in[0,1[$, since $h(\bar x)\leq h(\lambda\bar x+(1-\lambda)y)$ and $1-\kappa\lambda\leq2-\kappa-\lambda$, inequality \eqref{eq.kgFQC} implies
\[
\lambda(1-\kappa\lambda)\bar cD^2\leq\lambda(2-\kappa-\lambda)\bar cD^2\leq(1-\kappa\lambda)\Delta .
\]
Dividing by $1-\kappa\lambda>0$ and letting $\lambda\uparrow1$, we obtain $\bar cD^2\leq\Delta$. The argument of the implication (a)$\Rightarrow$(c) of Theorem \ref{thm.radial}, which does not require radial lower semicontinuity, gives \eqref{eq.dini} with $h'_-$ and $\sigma=\kappa\gamma$, and together with $\bar cD^2\leq\Delta$ we obtain
\[
\frac{\kappa\gamma}{2-\kappa}D^2=\Big(\kappa\bar c+\frac{\kappa\gamma}{2}\Big)D^2\leq\kappa \Delta+\frac{\kappa\gamma}{2}D^2\leq-h'_-(y;\bar x-y) .
\]
If $h$ is Gâteaux differentiable at $y$, then
\[
-h'_-(y;\bar x-y)=\langle \nabla h(y),y-\bar x\rangle\leq\|\nabla h(y)\|_*\,D ,
\]
and the last two inequalities in (a) follow.

(b) We follow the argument of \cite[Theorem 4]{HadjisavvasLara2026} with $x=\bar x$. Fix $t\in\,]0,1[$ and $n\geq1$, and let $s_i:=1-\frac{i}{n}(1-t)$, $i=0,\dots,n$, and $\lambda_i:=1-\frac{s_{i+1}}{s_i}\in\,]0,1[$, $i=0,\dots,n-1$, so that
\[
\lambda_i\bar x+(1-\lambda_i)(\bar x+s_id)=\bar x+s_{i+1}d,\qquad \lambda_i(1-\lambda_i)s_i^2=s_{i+1}(s_i-s_{i+1}).
\]
Since $\bar x+s_0d=y\in\dom h$, applying \eqref{eq.FEQC} to the point $\bar x+s_id$ with $\lambda=\lambda_i$, we see by induction on $i$ that all the points $\bar x+s_id$ belong to $\dom h$ and that each $\lambda_i$ gives
\[
h(\bar x+s_{i+1}d)\leq h(\bar x+s_id)-\frac{\gamma}{2}\,s_{i+1}(s_i-s_{i+1})D^2 .
\]
Summing these inequalities and using $\sum_{i=0}^{n-1}s_{i+1}(s_i-s_{i+1})=(1-t)-\frac{n+1}{2n}(1-t)^2$, we obtain
\[
h(\bar x+td)\leq h(y)-\frac{\gamma}{2}\Big((1-t)-\frac{n+1}{2n}(1-t)^2\Big)D^2 .
\]
As $n\to\infty$, the right-hand side tends to $h(y)-\frac{\gamma}{4}(1-t^2)D^2$, which gives \eqref{eq.A16}. Since $\bar x\in\argmin h$, we have $h(\bar x)\leq h(\bar x+td)$, and \eqref{eq.A16} implies
\[
\frac{\gamma}{4}(1-t^2)D^2\leq\Delta .
\]
Letting $t\downarrow0$, we obtain the inequality in (b).
\end{proof}

Combining condition (c) of Theorem \ref{thm.lim} with the first inequality in \eqref{eq.qg1}, we obtain $\frac{\kappa\gamma}{2-\kappa}\|y-\bar x\|^2\leq\langle v,y-\bar x\rangle\leq\|v\|_*\|y-\bar x\|$ for $v\in\partial h(y)$, which yields an error bound on Banach spaces. For $h$ locally Lipschitz on $\dom h\subseteq\mathbb{R}^n$ and $\partial=\partial^C$, a bound of this type is given in \cite[Proposition 37]{AhookhoshEtAl2026}, and for $h$ lower semicontinuous on $\mathbb{R}^n$ and the limiting subdifferential, the constant $\frac{2-\kappa}{\kappa\gamma}$ of the following corollary follows from \cite[Lemma 3.13]{BLY2026}.

\begin{corollary}[Error bound]\label{cor.eb}
Let $X$ be a Banach space, $h:X\to\overline{\mathbb{R}}$ proper and lower semicontinuous, $\partial$ a subdifferential, $\kappa\in\,]0,1]$, $\gamma>0$ and $\bar x\in\argmin h$. If $h$ belongs to the class $\mathcal{B}(\kappa,\gamma)$ with respect to $\bar x$, then for all $y\in\dom h$
\[
\|y-\bar x\|\leq\frac{2-\kappa}{\kappa\gamma}\operatorname{dist}\big(0,\partial h(y)\big) ,
\]
where the distance is measured in the dual norm and $\operatorname{dist}(0,\emptyset)=+\infty$.
\end{corollary}

\begin{remark}\label{rem.qg}
The constants in Proposition \ref{prop.qg} and Corollary \ref{cor.eb} are optimal. Indeed, let $\kappa\in\,]0,1]$, $\gamma>0$, $\bar c:=\frac{\kappa\gamma}{2(2-\kappa)}$ and $h(x):=\bar c\|x-\bar x\|^2$. Since $(2-\kappa)\bar c=\frac{\kappa\gamma}{2}$, for all $y\in X$ we have
\[
h'_-(y;\bar x-y)=-2\bar c\|y-\bar x\|^2=-\kappa\big(h(y)-h(\bar x)\big)-\frac{\kappa\gamma}{2}\|y-\bar x\|^2 .
\]
Thus condition (c) of Theorem \ref{thm.radial} holds with equality, and by Theorem \ref{thm.exato}(a), $h$ belongs to the class $\mathcal{B}(\kappa,\gamma)$ with $\gamma^*_h(\kappa)=\gamma$. In particular, the inequalities in \eqref{eq.qg1} are attained. On Hilbert spaces, the gradient of $h$ is
\[
\nabla h(y)=\frac{\kappa\gamma}{2-\kappa}\,(y-\bar x),
\]
and since $h$ is convex and differentiable, $\partial h(y)=\{\nabla h(y)\}$ for every subdifferential $\partial$. Hence the inequalities in \eqref{eq.qg2} and the bound in Corollary \ref{cor.eb} are also attained. Similarly, $g(x):=\frac{\gamma}{4}\|x-\bar x\|^2$ satisfies
\[
-2g'_-(y;\bar x-y)=\gamma\|y-\bar x\|^2 ,
\]
Theorem \ref{thm.exato}(b) applied to $g$ gives $\gamma^*_{\mathcal{A}}=\gamma$, and the bound in Proposition \ref{prop.qg}(b) is attained by $g$. When $X\neq\{0\}$, these equalities hold at every $y\neq\bar x$, with both sides positive. Since $h$ and $g$ belong to the classes $\mathcal{B}(\kappa,\gamma)$ and $\mathcal{A}(\gamma)$, respectively, none of the constants in Proposition \ref{prop.qg} and Corollary \ref{cor.eb} can be improved.
\end{remark}

Condition (c) of Theorem \ref{thm.lim} also implies a Polyak--{\L}ojasiewicz inequality. This inequality is given in \cite[Proposition 36]{AhookhoshEtAl2026} for $h$ locally Lipschitz on a convex domain of $\mathbb{R}^n$ with the Clarke subdifferential, and in \cite[Proposition 1]{HermantEtAl2024} for $h$ differentiable on $\mathbb{R}^n$. The following proposition extends it to lower semicontinuous functions on Banach spaces, with any subdifferential, and shows that the constant is optimal.

\begin{proposition}[Polyak--{\L}ojasiewicz inequality]\label{prop.pl}
Let $X$ be a Banach space, $h:X\to\overline{\mathbb{R}}$ proper and lower semicontinuous, $\partial$ a subdifferential, $\kappa\in\,]0,1]$, $\gamma>0$ and $\bar x\in\argmin h$. If $h$ belongs to class $\mathcal{B}(\kappa,\gamma)$ with respect to $\bar x$, then for all $y\in\dom h$ and $v\in\partial h(y)$ we have
\begin{equation}\label{eq.pl}
2\kappa^2\gamma\big(h(y)-h(\bar x)\big)\leq\|v\|_*^2 .
\end{equation}
Moreover, the constant $2\kappa^2\gamma$ is optimal, already in $X=\mathbb{R}$ with the Clarke subdifferential.
\end{proposition}
\begin{proof}
At $y=\bar x$ the inequality is trivial. Fix $y\in\dom h\setminus\{\bar x\}$ and $v\in\partial h(y)$, and let $\Delta:=h(y)-h(\bar x)\geq0$ and $D:=\|y-\bar x\|$. By Theorem \ref{thm.lim}, \eqref{eq.sub} holds with $\sigma=\kappa\gamma$, and using $2\sqrt{ab}\leq a+b$ for $a,b\geq 0$, we obtain
\[
\kappa D\sqrt{2\gamma\Delta}\leq\kappa\Delta+\frac{\kappa\gamma}{2}D^2\leq\langle v,y-\bar x\rangle\leq\|v\|_*D .
\]
Dividing by $D$ and squaring, we obtain \eqref{eq.pl}.

For the optimality, fix $r_0>0$ and let $\bar c:=\frac{\kappa\gamma}{2(2-\kappa)}$, $C:=\frac{(1-\kappa)\gamma}{2-\kappa}r_0^{2-\kappa}$, $f(r):=\bar cr^2+Cr^\kappa$ for $r\geq0$ and $g(x):=f(|x|)$ in $X=\mathbb{R}$, with $\bar x=0$. For all $r>0$ we have
\[
rf'(r)-\kappa f(r)=\frac{\kappa\gamma}{2}r^2 .
\]
For $y\neq0$ and $r:=|y|$, we have $g'_-(y;-y)=-rf'(r)$ and $g(y)-g(0)=f(r)$. By the previous equality, the quotient that defines $\gamma^*_g(\kappa)$ is
\[
\frac{2\big(rf'(r)-\kappa f(r)\big)}{\kappa r^2}=\gamma, \qquad y\neq0.
\]
Thus, by Theorem \ref{thm.exato}(a), $g$ belongs to class $\mathcal{B}(\kappa,\gamma)$ with $\gamma^*_g(\kappa)=\gamma$. Moreover, $g(r_0)=\frac{\gamma}{2}r_0^2$ and $f'(r_0)=\kappa\gamma r_0$. Since $g$ is of class $C^1$ near $r_0$, its Clarke subdifferential is $\partial^Cg(r_0)=\{f'(r_0)\}$, and
\[
|f'(r_0)|^2=\kappa^2\gamma^2r_0^2=2\kappa^2\gamma\,\big(g(r_0)-g(0)\big).
\]
Since $g(r_0)-g(0)=\frac{\gamma}{2}r_0^2>0$, no constant larger than $2\kappa^2\gamma$ satisfies \eqref{eq.pl} for $g$ at $y=r_0$ with $\partial=\partial^C$.
\end{proof}

\begin{remark}\label{rem.pl}
Since \eqref{eq.pl} holds whenever $h$ belongs to the class $\mathcal{B}(\kappa,\gamma)$ with $\gamma>0$, the best constant it provides for $h$ is
\[
2\sup\big\{\kappa^2\gamma^*_h(\kappa):\ \kappa\in\,]0,1],\ \gamma^*_h(\kappa)>0\big\},
\]
where $\gamma^*_h$ is defined before Theorem \ref{thm.exato}. For $a>0$ and $h(x)=a\|x-\bar x\|^2$, Remark \ref{rem.qg} with $\bar c=a$ gives
\[
\gamma^*_h(\kappa)=\frac{2a(2-\kappa)}{\kappa}, \qquad \kappa^2\gamma^*_h(\kappa)=2a\kappa(2-\kappa),
\]
whose supremum is $2a$, attained at $\kappa=1$. The constant $4a$ is exact on Hilbert spaces, since
\[
\|\nabla h(y)\|^2=4a\big(h(y)-h(\bar x)\big), \qquad y\in X.
\]
On $X=\mathbb{R}^n$ with the Euclidean norm, if $h$ is differentiable with $L$-Lipschitz gradient, then \eqref{eq.pl} divided by $2$ is the Polyak--{\L}ojasiewicz condition with constant $\kappa^2\gamma$. For $x_0\in\mathbb{R}^n$ and $x_{k+1}:=x_k-\frac{1}{L}\nabla h(x_k)$, Theorem 1 of \cite{KarimiNutiniSchmidt2016}, where this condition is inequality (3), gives
\[
h(x_k)-h(\bar x)\leq\Big(1-\frac{\kappa^2\gamma}{L}\Big)^k\big(h(x_0)-h(\bar x)\big),
\]
and the best rate this estimate provides is obtained with $\gamma=\gamma^*_h(\kappa)$ and the supremum of $\kappa^2\gamma^*_h(\kappa)$.
\end{remark}

For $\gamma\geq0$, every function $h$ in the class $\mathcal{B}(\kappa,\gamma)$ belongs to the class $\mathcal{A}(\kappa\gamma)$ \cite[Proposition 5]{KhanhLara2025}, and to the class $\mathcal{A}\big(\frac{2\kappa\gamma}{2-\kappa}\big)$ when $h$ is locally Lipschitz on $\mathbb{R}^n$ \cite[Proposition 5.3(a)]{BLYuan2026PPA}. Conversely, for differentiable $h$ in the class $\mathcal{A}(\gamma)$ satisfying an upper quadratic growth condition with constant $L$, inequality (86) in the proof of \cite[Lemma 4]{HermantEtAl2024}, combined with Proposition \ref{prop.A}, gives the class $\mathcal{B}\big(\kappa,\frac{\gamma}{\kappa}-L\big)$ for $\kappa<\frac{\gamma}{L}$. Propositions \ref{prop.AB} and \ref{prop.kappa}(c) show that both constants are optimal and hold on normed spaces for all $\kappa\in\,]0,1]$, the first without regularity assumptions and the second without differentiability.

\begin{proposition}[From the class $\mathcal{B}$ to the class $\mathcal{A}$]\label{prop.AB}
Let $h:X\to\overline{\mathbb{R}}$ be proper, $\bar x\in\argmin h$, $\kappa\in\,]0,1]$ and $\gamma\geq0$. If $h$ belongs to the class $\mathcal{B}(\kappa,\gamma)$ with respect to $\bar x$, then $h$ belongs to the class $\mathcal{A}\big(\frac{2\kappa\gamma}{2-\kappa}\big)$ with respect to $\bar x$. If $X\neq\{0\}$, the constant $\frac{2\kappa\gamma}{2-\kappa}$ cannot be improved.
\end{proposition}
\begin{proof}
Fix $y\in\dom h$ and $\lambda\in[0,1]$, and set $\Delta:=h(y)-h(\bar x)\geq0$, $D:=\|y-\bar x\|$ and $\bar c:=\frac{\kappa\gamma}{2(2-\kappa)}$. By Proposition \ref{prop.qg}(a), we have $\bar cD^2\leq\Delta$, which also holds for $\gamma=0$, since $\Delta\geq0$. As $\gamma\geq0$ and $2(1-\lambda)\leq2-\lambda$, we have
\begin{align*}
\lambda(1-\lambda)\frac{\kappa\gamma}{2-\kappa}D^2
&\leq\frac{\lambda(2-\lambda)\kappa\gamma}{2(2-\kappa)}D^2
=\kappa\lambda\bar cD^2+\lambda\Big(1-\frac{\lambda}{2-\kappa}\Big)\frac{\kappa\gamma}{2}D^2\\
&\leq\kappa\lambda\Delta+\lambda\Big(1-\frac{\lambda}{2-\kappa}\Big)\frac{\kappa\gamma}{2}D^2 .
\end{align*}
Since \eqref{eq.kgFQC} can be written as
\[
h(\lambda\bar x+(1-\lambda)y)\leq h(y)-\kappa\lambda\Delta-\lambda\Big(1-\frac{\lambda}{2-\kappa}\Big)\frac{\kappa\gamma}{2}D^2 ,
\]
we conclude that
\[
h(\lambda\bar x+(1-\lambda)y)\leq h(y)-\lambda(1-\lambda)\frac{\kappa\gamma}{2-\kappa}D^2 ,
\]
which is \eqref{eq.FEQC} with modulus $\frac{2\kappa\gamma}{2-\kappa}$.

For the optimality, let $X\neq\{0\}$ and $q:=\bar c\|\cdot-\bar x\|^2$. If $\gamma>0$, then $q$ belongs to the class $\mathcal{B}(\kappa,\gamma)$ by Remark \ref{rem.qg}. Since $-2q'_-(y;\bar x-y)=4\bar c\|y-\bar x\|^2$, Theorem \ref{thm.exato}(b) applied to $q$ gives $\gamma^*_{\mathcal{A}}=4\bar c=\frac{2\kappa\gamma}{2-\kappa}$, so that $q$ does not belong to the class $\mathcal{A}(\gamma')$ for any $\gamma'>\frac{2\kappa\gamma}{2-\kappa}$. If $\gamma=0$, every constant function belongs to the class $\mathcal{B}(\kappa,0)$ and to no class $\mathcal{A}(\gamma')$ with $\gamma'>0$. Hence, in both cases, the constant $\frac{2\kappa\gamma}{2-\kappa}$ cannot be improved.
\end{proof}

The previous results treat each $\kappa$ separately. Since condition (c) of Theorem \ref{thm.radial} is affine in $\kappa$ and in $\kappa\gamma$, the function $\kappa\mapsto\kappa\gamma^*_h(\kappa)$ is an infimum of affine functions of $\kappa$. For $\bar x\in\argmin h$, $S\subseteq\dom h\setminus\{\bar x\}$, $y\in S$ and $\kappa\in[0,1]$, let
\begin{equation}\label{eq.gS}
q_y:=\frac{2\big(h(y)-h(\bar x)\big)}{\|y-\bar x\|^2},\qquad g_y(\kappa):=\frac{-2h'_-(y;\bar x-y)}{\|y-\bar x\|^2}-\kappa q_y,
\end{equation}
with $g_y(\kappa)\in\mathbb{R}\cup\{\pm\infty\}$, and let
\[
\mu_S:=\inf_{y\in S}q_y,\qquad \Gamma_S(\kappa):=\inf_{y\in S}g_y(\kappa),\qquad \Gamma_h:=\Gamma_{\dom h\setminus\{\bar x\}} .
\]
Thus $\mu_S$ is the best constant $\mu$ in $\frac{\mu}{2}\|y-\bar x\|^2\leq h(y)-h(\bar x)$ for $y\in S$. Under the assumptions of Theorem \ref{thm.radial}, Theorem \ref{thm.exato} gives, for $\kappa\in\,]0,1]$,
\[
\Gamma_h(\kappa)=\kappa\gamma^*_h(\kappa),\qquad \Gamma_h(0)=\gamma^*_{\mathcal{A}},
\]
and $h$ belongs to the class $\mathcal{A}(\gamma)$, with $\gamma\geq0$, if and only if $\gamma\leq\Gamma_h(0)$. For $h$ differentiable on $\mathbb{R}^n$ with the Euclidean norm and nonnegative moduli, the monotonicity of $\Gamma_h$ is given in \cite[Observation 5]{HinderSidfordSohoni2020}, and for $h$ with Lipschitz gradient the inequality $\Gamma_h(\kappa)\leq\Gamma_h(0)$ is given in \cite[Appendix A.1]{HinderSidfordSohoni2020}.

The following proposition holds without differentiability, on normed spaces and for moduli of any sign, and adds the concavity of $\Gamma_h$, a lower bound for $\gamma^*_h(\kappa)$ obtained from a single known modulus, the limit of $\kappa\gamma^*_h(\kappa)$ as $\kappa\downarrow0$ and the optimal constant for the passage from the class $\mathcal{A}$ to the class $\mathcal{B}$.

\begin{proposition}[Dependence on $\kappa$]\label{prop.kappa}
Let $h$ and $\bar x$ be as in Theorem \ref{thm.radial}.
\begin{enumerate}[(a)]
\item The function $\Gamma_h$ is concave and nonincreasing on $[0,1]$.
\item If $h$ belongs to the class $\mathcal{B}(\kappa_1,\gamma_1)$ with respect to $\bar x$ for some $\kappa_1\in\,]0,1]$ and some $\gamma_1\in\mathbb{R}$, then
\[
\lim_{\kappa\downarrow0}\kappa\gamma^*_h(\kappa)=\Gamma_h(0)
\]
and, for all $\kappa\in\,]0,\kappa_1[$,
\[
\Big(\frac{1}{\kappa}-\frac{1}{\kappa_1}\Big)\Gamma_h(0)+\gamma_1\leq\gamma^*_h(\kappa) .
\]
In particular, if $h$ also belongs to the class $\mathcal{A}(\gamma_0)$ with respect to $\bar x$, this bound holds with $\gamma_0$ in place of $\Gamma_h(0)$.
\item If $h$ belongs to the class $\mathcal{A}(\gamma_0)$ with respect to $\bar x$ and there exists $L\geq0$ such that, for all $y\in\dom h$,
\[
h(y)-h(\bar x)\leq\frac{L}{2}\|y-\bar x\|^2 ,
\]
then $h$ belongs to the class $\mathcal{B}\big(\kappa,\frac{\gamma_0}{\kappa}-L\big)$ with respect to $\bar x$ for all $\kappa\in\,]0,1]$. If $X\neq\{0\}$, the constant $\frac{\gamma_0}{\kappa}-L$ cannot be improved for any $\gamma_0$ and $L$ with $0\leq\gamma_0\leq2L$.
\end{enumerate}
\end{proposition}
\begin{proof}
Let $q_y$ and $g_y$ be as in \eqref{eq.gS}, with $S=\dom h\setminus\{\bar x\}$. Since $\bar x\in\argmin h$, we have $q_y\geq0$, and each $g_y$ is either affine and nonincreasing in $\kappa$ or constantly equal to $+\infty$ or to $-\infty$. Moreover, $\Gamma_h=\inf_{y\in S}g_y$.

(a) The hypograph of $\Gamma_h$ is the intersection of the hypographs of the functions $g_y$, which are convex, and an infimum of nonincreasing functions is nonincreasing.

(b) By Theorem \ref{thm.exato}(a), for all $y\in S$ we have
\[
\kappa_1\gamma_1\leq\kappa_1\gamma^*_h(\kappa_1)=\Gamma_h(\kappa_1)\leq g_y(\kappa_1),
\]
and by (a) it follows that $-\infty<\Gamma_h(\kappa_1)\leq\Gamma_h(0)$. Let $\kappa\in\,]0,\kappa_1[$ and $\theta:=\frac{\kappa}{\kappa_1}\in\,]0,1[$. Since $g_y$ does not take the value $-\infty$, it is either affine or constantly equal to $+\infty$, and in both cases
\[
(1-\theta)\,\Gamma_h(0)+\kappa\gamma_1\leq(1-\theta)\,g_y(0)+\theta\,g_y(\kappa_1)=g_y(\kappa) .
\]
Taking the infimum over $y\in S$ and using (a), we obtain
\[
\Big(1-\frac{\kappa}{\kappa_1}\Big)\Gamma_h(0)+\kappa\gamma_1\leq\Gamma_h(\kappa)=\kappa\gamma^*_h(\kappa)\leq\Gamma_h(0) .
\]
Dividing the first inequality by $\kappa$ yields the bound in (b), and letting $\kappa\downarrow0$ gives the limit. If $h$ belongs to the class $\mathcal{A}(\gamma_0)$, Theorem \ref{thm.exato}(b) implies $\gamma_0\leq\Gamma_h(0)$, and since $\frac{1}{\kappa}-\frac{1}{\kappa_1}>0$, the bound holds with $\gamma_0$ in place of $\Gamma_h(0)$.

(c) Fix $\kappa\in\,]0,1]$. For $y\in S$, the assumption gives $q_y\leq L$, and by Theorem \ref{thm.exato}(b) we have $\gamma_0\leq\Gamma_h(0)\leq g_y(0)$. Thus
\[
\gamma_0-\kappa L\leq g_y(0)-\kappa q_y=g_y(\kappa) ,
\]
and taking the infimum over $y\in S$, we obtain $\gamma_0-\kappa L\leq\Gamma_h(\kappa)=\kappa\gamma^*_h(\kappa)$. By Theorem \ref{thm.exato}(a), $h$ belongs to the class $\mathcal{B}\big(\kappa,\frac{\gamma_0}{\kappa}-L\big)$.

 To prove the optimality, let $X\neq\{0\}$ and $0\leq\gamma_0\leq2L$. The inequality $\gamma_0\leq2L$ is not restrictive, since by Proposition \ref{prop.qg}(b) it holds whenever $\dom h\neq\{\bar x\}$. Let $b:=\frac{L}{2}-\frac{\gamma_0}{4}$, so that $0\leq b$, and
\[
h_0(x):=\begin{cases}\dfrac{\gamma_0}{4}\|x-\bar x\|^2 & \text{if } \|x-\bar x\|\leq1,\\[8pt] \dfrac{\gamma_0}{4}\|x-\bar x\|^2+b & \text{if } \|x-\bar x\|>1.\end{cases}
\]
The function $h_0$ is lower semicontinuous, $\bar x\in\argmin h_0$ and $h_0(x)-h_0(\bar x)\leq\frac{L}{2}\|x-\bar x\|^2$ for all $x\in X$. For $y\neq\bar x$ and small $\varepsilon>0$, the points $y$ and $y_\varepsilon$ lie in the same region, and we obtain
\[
-2(h_0)'_-(y;\bar x-y)=\gamma_0\|y-\bar x\|^2 .
\]
Thus $g_y(\kappa)=\gamma_0-\kappa q_y$, where $q_y=\frac{\gamma_0}{2}$ if $\|y-\bar x\|\leq1$ and $q_y=\frac{\gamma_0}{2}+\frac{2b}{\|y-\bar x\|^2}$ if $\|y-\bar x\|>1$. Letting $\|y-\bar x\|\downarrow1$, we see that the supremum of $q_y$ over $y\neq\bar x$ is $\frac{\gamma_0}{2}+2b=L$, so that $\Gamma_{h_0}(0)=\gamma_0$ and
\[
\kappa\gamma^*_{h_0}(\kappa)=\Gamma_{h_0}(\kappa)=\gamma_0-\kappa L .
\]
Hence, by Theorem \ref{thm.exato}, $h_0$ belongs to the class $\mathcal{A}(\gamma_0)$ and does not belong to the class $\mathcal{B}(\kappa,\gamma)$ for any $\gamma>\frac{\gamma_0}{\kappa}-L$, and the constant cannot be improved.
\end{proof}

\begin{remark}\label{rem.kappa}
 Since $\frac{1-t^2}{4}=\frac{\lambda}{2}\big(1-\frac{\lambda}{2}\big)$ for $t=1-\lambda$, inequality \eqref{eq.A16} is the limit of \eqref{eq.kgFQC} as $\kappa\to0$ with $\kappa\gamma$ fixed. Thus the class $\mathcal{A}$ is the endpoint $\kappa=0$ of the family \eqref{eq.dini}, and when $h$ belongs to the class $\mathcal{B}(\kappa_1,\gamma_1)$ for some $\kappa_1\in\,]0,1]$, Proposition \ref{prop.kappa}(b) shows that $\gamma^*_{\mathcal{A}}=\Gamma_h(0)$ is the limit of $\kappa\gamma^*_h(\kappa)$ as $\kappa\downarrow0$. By Theorem \ref{thm.exato}(b), this limit is the exact modulus of $h$ in the class $\mathcal{A}$ if $0\leq\gamma^*_{\mathcal{A}}$, whereas $h$ belongs to no class $\mathcal{A}(\gamma)$ if $\gamma^*_{\mathcal{A}}<0$. The second case occurs for the function of Example \ref{ex.delta}.
\end{remark}

The quantities $\mu_S$ and $\Gamma_S$ depend on the set $S$, and in applications the relevant sets are the sublevel sets around $\bar x$. For $\zeta>0$, let $\mathcal{L}_\zeta:=\{x\in X:\ h(x)\leq h(\bar x)+\zeta\}$, $S_\zeta:=\mathcal{L}_\zeta\setminus\{\bar x\}$ and $\delta(\zeta):=\sup\{\|y-\bar x\|:\ y\in\mathcal{L}_\zeta\}$. The following theorem shows that, as $\zeta\downarrow0$, the quantities $\mu_{S_\zeta}$ and $\Gamma_{S_\zeta}$ tend to values determined by the second derivative of $h$ at $\bar x$. Thus, near the minimizer, the optimal quadratic growth constant and the exact moduli are determined by the curvature of $h$ at $\bar x$. When $X$ is a Banach space and $\mathcal H:X\to X^*$ is linear and continuous, let $\lambda_{\mathcal H}:=\inf_{\|u\|=1}\langle\mathcal Hu,u\rangle$.

\begin{theorem}[Local moduli]\label{thm.local}
Let $X$ be a Banach space, $h:X\to\overline{\mathbb{R}}$ proper, $\bar x\in\argmin h$ and $r_0>0$. Suppose that $h$ is finite and Fréchet differentiable on $B(\bar x,r_0)$, that $\nabla h:B(\bar x,r_0)\to X^*$ is Fréchet differentiable at $\bar x$, with derivative $\mathcal H:X\to X^*$, and that $\delta(\zeta)\to0$ as $\zeta\downarrow0$. Then, 
\[
\lim_{\zeta\downarrow0}\mu_{S_\zeta}=\lambda_{\mathcal H}\qquad\text{and}\qquad\lim_{\zeta\downarrow0}\Gamma_{S_\zeta}(\kappa)=(2-\kappa)\lambda_{\mathcal H},  \qquad \kappa\in[0,1].
\]
\end{theorem}
\begin{proof}
Since $\bar x$ is a minimizer and $h$ is Fréchet differentiable at $\bar x$, we have $\nabla h(\bar x)=0$. Fix $\kappa\in[0,1]$ and $\varepsilon>0$, and let $Q(u):=\langle\mathcal Hu,u\rangle$, so that $\lambda_{\mathcal H}\leq Q(u)\leq\|\mathcal H\|$ for $\|u\|=1$. By the differentiability of $\nabla h$ at $\bar x$, there exists $r_1\in\,]0,r_0[$ such that, for all $v\in X$ with $\|v\|<r_1$,
\[
\|\nabla h(\bar x+v)-\mathcal Hv\|_*\leq\varepsilon\|v\| .
\]
Since $\delta(\zeta)\to0$, there exists $\zeta_1>0$ such that $\delta(\zeta)<r_1$ for all $\zeta\in\,]0,\zeta_1]$. For $v\in X$ with $0<\|v\|<r_1$, let $D:=\|v\|$, $u:=\frac{v}{D}$ and $y:=\bar x+v$. As $h$ is Fréchet differentiable at $y$ and $\langle\mathcal Hv,v\rangle=Q(u)D^2$, we have
\[
-h'_-(y;\bar x-y)=\langle\nabla h(y),v\rangle\qquad\text{and}\qquad\big|\langle\nabla h(y),v\rangle-Q(u)D^2\big|\leq\varepsilon D^2 .
\]
The function $\phi(t):=h(\bar x+tv)-\frac{t^2}{2}Q(u)D^2$ is differentiable on $[0,1]$, with
\[
|\phi'(t)|=\big|\langle\nabla h(\bar x+tv),v\rangle-tQ(u)D^2\big|\leq\varepsilon tD^2\leq\varepsilon D^2 .
\]
The mean value theorem gives
\[
\Big|h(y)-h(\bar x)-\frac{1}{2}Q(u)D^2\Big|=|\phi(1)-\phi(0)|\leq\varepsilon D^2 .
\]
By the definitions of $q_y$ and $g_y$ in \eqref{eq.gS}, these estimates imply
\begin{equation}\label{eq.loc}
|q_y-Q(u)|\leq2\varepsilon,\qquad\big|g_y(\kappa)-(2-\kappa)Q(u)\big|\leq2\varepsilon(1+\kappa)\leq4\varepsilon .
\end{equation}

Let $\zeta\in\,]0,\zeta_1]$. Every $y\in S_\zeta$ satisfies $0<\|y-\bar x\|\leq\delta(\zeta)<r_1$, and since $Q(u)\geq\lambda_{\mathcal H}$, estimate \eqref{eq.loc} gives
\[
\lambda_{\mathcal H}-2\varepsilon\leq\mu_{S_\zeta},\qquad(2-\kappa)\lambda_{\mathcal H}-4\varepsilon\leq\Gamma_{S_\zeta}(\kappa) .
\]
On the other hand, fix $u\in X$ with $\|u\|=1$ and $Q(u)\leq\lambda_{\mathcal H}+\varepsilon$. Since $h$ is continuous at $\bar x$, there exists $t\in\,]0,r_1[$ such that $y:=\bar x+tu$ satisfies $h(y)\leq h(\bar x)+\zeta$. Thus $y\in S_\zeta$, and \eqref{eq.loc} implies
\[
\mu_{S_\zeta}\leq q_y\leq\lambda_{\mathcal H}+3\varepsilon,\qquad\Gamma_{S_\zeta}(\kappa)\leq g_y(\kappa)\leq(2-\kappa)\lambda_{\mathcal H}+6\varepsilon .
\]
Hence both bounds hold for all $\zeta\in\,]0,\zeta_1]$, and since $\varepsilon>0$ is arbitrary, we obtain both limits.
\end{proof}
\begin{remark}\label{rem.local}
We always have $\lambda_{\mathcal H}\geq0$, since in the proof $0\leq q_y$ and $|q_y-Q(u)|\leq2\varepsilon$ for every $\varepsilon>0$. Consequently, the limits in Theorem \ref{thm.local} are positive if and only if $\lambda_{\mathcal H}>0$. If $\lambda_{\mathcal H}>0$, the proof also shows that, for small $\zeta$, the function $t\mapsto h(\bar x+tu)$ is increasing on $]0,\delta(\zeta)]$ for every $u\in X$ with $\|u\|=1$. Hence $\mathcal{L}_\zeta$ is star-shaped with respect to $\bar x$, and, by Theorem \ref{thm.exato}, the exact moduli in the classes $\mathcal{A}$ and $\mathcal{B}$ of the function $h_\zeta$, equal to $h$ on $\mathcal{L}_\zeta$ and to $+\infty$ elsewhere, tend to $2\lambda_{\mathcal H}$ and $\frac{(2-\kappa)\lambda_{\mathcal H}}{\kappa}$, respectively. Since
\[
2\lambda_{\mathcal H}=\frac{2\kappa}{2-\kappa}\cdot\frac{(2-\kappa)\lambda_{\mathcal H}}{\kappa},
\]
in the limit the constant of Proposition \ref{prop.AB} is attained and the bound of Proposition \ref{prop.kappa}(b) becomes an equality. For $h$ of class $C^2$ on $\mathbb{R}^d$, with a unique minimizer and quadratic growth, \cite[Proposition 6]{HermantEtAl2024} shows that $h$ is strongly convex near $\bar x$, and Theorem \ref{thm.local} gives the limiting values of the moduli on the sublevel sets in this case.
\end{remark}

The following example shows that the assumption on $\delta(\zeta)$ in Theorem \ref{thm.local} cannot be removed.

\begin{example}\label{ex.delta}
Let $X=\mathbb{R}$ and
\[
h(x):=\frac{x^2}{1+x^4}.
\]
The function $h$ is of class $C^\infty$, has the unique minimizer $\bar x=0$ and $h''(0)=2$, so that $\lambda_{\mathcal H}=2$. For $y\neq0$,
\[
q_y=\frac{2h(y)}{y^2}=\frac{2}{1+y^4}.
\]
Since $h(y)\leq\frac{1}{y^2}$, the set $\mathcal{L}_\zeta$ contains all $y$ with $|y|\geq\zeta^{-1/2}$. Hence
\[\delta(\zeta)=\sup\{|y|:\ y\in\mathcal{L}_\zeta\}=+\infty\]
and $\mu_{S_\zeta}=\inf_{y\in S_\zeta}q_y=0$ for all $\zeta>0$. Thus $\mu_{S_\zeta}$ does not tend to $\lambda_{\mathcal H}$ as $\zeta\downarrow0$.  This function also shows that $\gamma^*_{\mathcal{A}}$ can be negative for a function in the class $\mathcal{B}$. Indeed, for $y\neq0$ and $w:=y^4$ we have \[ g_y(\kappa)=\frac{4(1-w)}{(1+w)^2}-\frac{2\kappa}{1+w}. \] Minimizing over $w>0$, we obtain $\gamma^*_{\mathcal{A}}=-\frac{1}{2}$, attained at $w=3$, and $\gamma^*_h(1)=-\frac{9}{8}$, attained at $w=\frac{5}{3}$.
\end{example}
 
\section{Reduction to one variable}\label{sec.polar}

In this section we reduce the infimum $\gamma^*_h(\kappa)$ of Theorem \ref{thm.exato} to a problem in one variable for polar and radial functions and for compositions of radial functions with linear maps, and we give an explicit formula for positively homogeneous functions. Thus the constants of Section \ref{sec.modulos} can be computed explicitly, and in the examples we obtain closed-form expressions.

Functions of the form $f(\|x\|)\,q(x/\|x\|)$ appear in several works. With zero modulus, $f$ quasar-convex, $f(0)=0$ and $q$ nonnegative of class $C^1$, quasar-convexity is proved in \cite[Appendix D.3, item 4]{HinderSidfordSohoni2020} on bounded star-shaped subsets of $\mathbb{R}^n$ with boundary of class $C^1$. With $q\geq1$, strong quasar-convexity is established in \cite[Appendix A.2, Proposition 8]{HermantEtAl2024} for differentiable $q$, and strong star quasiconvexity in \cite[Proposition 21]{KhanhLara2025}, in both cases with the modulus of $f$. The following proposition gives $\gamma^*_h(\kappa)$ without differentiability, on normed spaces and for moduli of any sign, when the domain is a ball and $q$ is bounded and bounded away from zero.

Let $X\neq\{0\}$, $\mathbb{S}:=\{u\in X:\ \|u\|=1\}$, $R>0$ or $R=+\infty$, $I:=\{r\in\mathbb{R}:\ 0\leq r\leq R\}$ and $K:=\{x\in X:\ \|x-\bar x\|\leq R\}$. Consider a lower semicontinuous function $f:I\to[0,+\infty[$ with $f(0)=0$, a function $q:\mathbb{S}\to\,]0,+\infty[$ with $q_{\min}:=\inf_{\mathbb{S}}q>0$ and $q_{\max}:=\sup_{\mathbb{S}}q<+\infty$, and the polar function
\[
h(x):=\begin{cases}f(\|x-\bar x\|)\,q\Big(\frac{x-\bar x}{\|x-\bar x\|}\Big), & \text{if } x\in K\setminus\{\bar x\},\\ 0, & \text{if } x=\bar x,\\ +\infty, & \text{otherwise}.\end{cases}
\]
By analogy with Definition \ref{def.dini}, the lower Dini derivative of $f$ at $r\in I\setminus\{0\}$ in the direction $-1$ is
\[
f'_-(r;-1):=\liminf_{\delta\downarrow0}\frac{f(r-\delta)-f(r)}{\delta} .
\]
When $f$ is differentiable at $r$, we have $f'_-(r;-1)=-f'(r)$. For $\kappa\in[0,1]$, let
\[
b_\kappa(r):=rf'_-(r;-1)+\kappa f(r),\qquad \beta_f(\kappa):=\sup_{r\in I\setminus\{0\}}\frac{b_\kappa(r)}{r^2} .
\]

\begin{proposition}[Polar functions]\label{prop.polar}
For the polar function $h$, the following statements hold.
\begin{enumerate}[(a)]
\item For $\kappa\in\,]0,1]$ and $\gamma\in\mathbb{R}$, the function $h$ belongs to the class $\mathcal{B}(\kappa,\gamma)$ with respect to $\bar x$ if and only if $\kappa\gamma\leq\Gamma_h(\kappa)$.
\item For $\gamma\geq0$, the function $h$ belongs to the class $\mathcal{A}(\gamma)$ with respect to $\bar x$ if and only if $\gamma\leq\Gamma_h(0)$.
\item For all $\kappa\in[0,1]$,
\[
\Gamma_h(\kappa)=\begin{cases}-2q_{\min}\,\beta_f(\kappa) & \text{if } \beta_f(\kappa)\leq0,\\ -2q_{\max}\,\beta_f(\kappa) & \text{if } \beta_f(\kappa)>0.\end{cases}
\]
\end{enumerate}
\end{proposition}
\begin{proof}
Since $h\geq0=h(\bar x)$, we have $\bar x\in\argmin h$ and $\dom h=K$. On the ray with direction $u\in\mathbb{S}$, we have $h(\bar x+su)=f(s)\,q(u)$ for $s\in I$, so that $h$ is radially lsc with respect to $\bar x$. For $u\in\mathbb{S}$ and $r\in I\setminus\{0\}$, let $y:=\bar x+ru$ and let $g_y$ be as in \eqref{eq.gS}.

(a) By Theorem \ref{thm.exato}(a), $h$ belongs to the class $\mathcal{B}(\kappa,\gamma)$ if and only if $\gamma\leq\gamma^*_h(\kappa)$, which is equivalent to $\kappa\gamma\leq\Gamma_h(\kappa)$, since $\Gamma_h(\kappa)=\kappa\gamma^*_h(\kappa)$.

(b) This follows from Theorem \ref{thm.exato}(b), since $\gamma^*_{\mathcal{A}}=\Gamma_h(0)$.

(c) Fix $\kappa\in[0,1]$. For $\varepsilon\in\,]0,1]$ we have
\[
h(y+\varepsilon(\bar x-y))=f((1-\varepsilon)r)\,q(u).
\]
Since $q(u)>0$ and $h(y)-h(\bar x)=f(r)\,q(u)$, the change $\delta:=\varepsilon r$ in the definition of $f'_-(r;-1)$ gives
\[
h'_-(y;\bar x-y)=q(u)\,rf'_-(r;-1)\qquad\text{and}\qquad q_y=\frac{2q(u)\,f(r)}{r^2},
\]
and, by the definition of $g_y$,
\[
g_y(\kappa)=-\frac{2q(u)\,b_\kappa(r)}{r^2}.
\]
Taking the infimum over $u\in\mathbb{S}$ and $r\in I\setminus\{0\}$, we obtain
\[
\Gamma_h(\kappa)=-2\sup_{r\in I\setminus\{0\}}\ \sup_{u\in\mathbb{S}}\frac{q(u)\,b_\kappa(r)}{r^2} .
\]
The supremum over $u$ equals $q_{\min}\frac{b_\kappa(r)}{r^2}$ if $b_\kappa(r)\leq0$ and $q_{\max}\frac{b_\kappa(r)}{r^2}$ if $b_\kappa(r)>0$. If $\beta_f(\kappa)\leq0$, all the values $b_\kappa(r)$ are nonpositive, and we obtain $\Gamma_h(\kappa)=-2q_{\min}\beta_f(\kappa)$. If $\beta_f(\kappa)>0$, the values of $r$ with $b_\kappa(r)\leq0$ do not affect the supremum, and it follows that $\Gamma_h(\kappa)=-2q_{\max}\beta_f(\kappa)$. This proves (c).
\end{proof}

For nonnegative moduli, that is, when $\beta_f(\kappa)\leq0$, item (c) gives $\Gamma_h(\kappa)=q_{\min}\Gamma_f(\kappa)$, where $\Gamma_f(\kappa):=-2\beta_f(\kappa)$ is the value corresponding to $q\equiv1$. When $q\equiv1$, the polar function is radial and $q_{\min}=q_{\max}=1$, so that Proposition \ref{prop.polar}(c) gives $\Gamma_h=-2\beta_f$ for either sign of $\beta_f$. Items (a) and (b) of that proposition, with $b_\kappa(r)=rf'_-(r;-1)+\kappa f(r)$, yield the following corollary. For the class $\mathcal{B}$, it is the analogue of \cite[Corollary 3.1]{MatosAsconaEtAl2026}, which gives the exact modulus of strong quasiconvexity of radial functions on Hilbert spaces.

\begin{corollary}[Radial functions]\label{cor.radial}
Let $X$, $f$, $R$, $I$ and $K$ be as in Proposition \ref{prop.polar}, and let $h$ be the polar function with $q\equiv1$, so that $h(x)=f(\|x-\bar x\|)$ for $x\in K$ and $h(x)=+\infty$ for $x\notin K$.
\begin{enumerate}[(a)]
\item For $\kappa\in\,]0,1]$ and $\gamma\in\mathbb{R}$, the function $h$ belongs to the class $\mathcal{B}(\kappa,\gamma)$ with respect to $\bar x$ if and only if, for all $r\in I\setminus\{0\}$,
\[
rf'_-(r;-1)\leq-\kappa f(r)-\frac{\kappa\gamma}{2}r^2 .
\]
\item For $\gamma\geq0$, the function $h$ belongs to the class $\mathcal{A}(\gamma)$ with respect to $\bar x$ if and only if, for all $r\in I\setminus\{0\}$,
\[
f'_-(r;-1)\leq-\frac{\gamma}{2}r .
\]
\end{enumerate}
\end{corollary}

Theorem \ref{thm.radial} and Proposition \ref{prop.A} directly give the exact moduli of functions that are positively homogeneous with respect to $\bar x$ on an arbitrary star-shaped domain. For $\gamma\geq0$, $X=\mathbb{R}^n$, $K$ closed and convex and $\alpha<2$, the condition in Corollary \ref{cor.homog}(a) is equivalent to \cite[Lemmas 3(b) and 4(b)]{BritoLaraLiu2025}.

\begin{corollary}[Positively homogeneous functions]\label{cor.homog}
Let $K\subseteq X$ be star-shaped with respect to $\bar x$, $\alpha>0$ and $h:X\to[0,+\infty]$ with $\dom h=K$ such that, for all $y\in K$ and $t\in[0,1]$,
\[
h(\bar x+t(y-\bar x))=t^\alpha h(y) .
\]
\begin{enumerate}[(a)]
\item For $\kappa\in\,]0,1]$ and $\gamma\in\mathbb{R}$, the function $h$ belongs to the class $\mathcal{B}(\kappa,\gamma)$ with respect to $\bar x$ if and only if, for all $y\in K$,
\[
\frac{\kappa\gamma}{2}\|y-\bar x\|^2\leq(\alpha-\kappa)\,h(y) .
\]
\item For $\gamma\geq0$, the function $h$ belongs to the class $\mathcal{A}(\gamma)$ with respect to $\bar x$ if and only if, for all $y\in K$,
\[
\frac{\gamma}{2}\|y-\bar x\|^2\leq\alpha\,h(y) .
\]
\end{enumerate}
\end{corollary}
\begin{proof}
Taking $t=0$, homogeneity gives $h(\bar x)=0\leq h$, so that $\bar x\in\argmin h$. Along each segment $[\bar x,y]$ with $y\in K$, the function $h$ is given by $t\mapsto t^\alpha h(y)$, which is continuous. Thus $h$ is radially lsc with respect to $\bar x$. For $y\in K$ and $\varepsilon\in\,]0,1]$, we have \[h(y+\varepsilon(\bar x-y))=(1-\varepsilon)^\alpha h(y).\]
Hence
\[
h'_-(y;\bar x-y)=\lim_{\varepsilon\downarrow0}\frac{(1-\varepsilon)^\alpha-1}{\varepsilon}\,h(y)=-\alpha\,h(y) .
\]

(a) By Theorem \ref{thm.radial}, $h$ belongs to the class $\mathcal{B}(\kappa,\gamma)$ if and only if, for all $y\in K$,
\[
-\alpha\,h(y)\leq-\kappa\,h(y)-\frac{\kappa\gamma}{2}\|y-\bar x\|^2 ,
\]
which is the inequality in (a).

(b) By Proposition \ref{prop.A}, $h$ belongs to the class $\mathcal{A}(\gamma)$ if and only if, for all $y\in K$,
\[
-\alpha\,h(y)\leq-\frac{\gamma}{2}\|y-\bar x\|^2 ,
\]
that is, the inequality in (b).
\end{proof}

\begin{remark}\label{rem.homog}
\begin{enumerate}[(i)]
\item Let
\[
m_h:=\inf_{y\in K\setminus\{\bar x\}}\frac{h(y)}{\|y-\bar x\|^2} .
\]
For $\kappa\in\,]0,1]$ with $\kappa\leq\alpha$, items (a) and (b) of Corollary \ref{cor.homog} give the exact moduli
\[
\gamma^*_h(\kappa)=\frac{2(\alpha-\kappa)}{\kappa}\,m_h,\qquad\gamma^*_{\mathcal{A}}=2\alpha\,m_h .
\]
If $\kappa>\alpha$, $\alpha<2$ and $h(y)>0$ for some $y\in K$, then $h$ does not belong to the class $\mathcal{B}(\kappa,\gamma)$ for any $\gamma\in\mathbb{R}$, since $\alpha-\kappa<0$ and, as $t\downarrow0$,
\[
t^{-2}\,h(\bar x+t(y-\bar x))=t^{\alpha-2}\,h(y)\to+\infty .
\]
\item If $X\neq\{0\}$, $0<R<+\infty$ and $K$ is the closed ball of radius $R$ centered at $\bar x$, then $m_h=R^{\alpha-2}$ for the function given by $h(x):=\|x-\bar x\|^\alpha$ for $x\in K$ and $h(x):=+\infty$ for $x\notin K$, with $0<\alpha\leq2$. On $X=\mathbb{R}^n$ with the Euclidean norm, $\bar x=0$ and $p\in\,]0,1[$, the function given by $h(x):=\|x\|_p^p$ for $x\in K$ and $h(x):=+\infty$ for $x\notin K$ is positively homogeneous of degree $p$ and satisfies $m_h=R^{p-2}$. Indeed, since $\|y\|\leq\|y\|_p$, for $0<\|y\|\leq R$ we have \[ R^{p-2}\leq\|y\|^{p-2}\leq\frac{\|y\|_p^p}{\|y\|^2}, \] with equality at $y=Re_1$. By item (i), $\gamma^*_h(\kappa)=\frac{2(p-\kappa)}{\kappa}R^{p-2}$ for $\kappa\in\,]0,p]$, which recovers \cite[Proposition 4.2]{BLY2026}.
\item For $h=f(\|\cdot-\bar x\|)$ on the closed ball of radius $R$ centered at $\bar x$, with $f$ continuous on $[0,R]$, $f(0)=0$ and $f$ of class $C^1$ and strictly increasing on $]0,R]$, Corollary \ref{cor.radial}(b) gives the exact modulus in the class $\mathcal{A}$,
\[
\gamma^*_{\mathcal{A}}=\inf_{r\in\,]0,R]}\frac{2f'(r)}{r} .
\]
On Hilbert spaces, it is twice the exact modulus of strong quasiconvexity of $h$ on this ball, given in \cite[Corollary 3.1]{MatosAsconaEtAl2026}. For example, for $h=\|\cdot-\bar x\|^\alpha$ with $0<\alpha<2$, Corollary \ref{cor.homog}(b) and item (ii) give $\gamma^*_{\mathcal{A}}=2\alpha R^{\alpha-2}$, and the modulus of strong quasiconvexity is $\alpha R^{\alpha-2}$ \cite[Example 3.1]{MatosAsconaEtAl2026}.
\end{enumerate}
\end{remark}

\begin{remark}\label{rem.comp}
Let $Y$ be a normed space, $A:X\to Y$ linear and continuous, $\nu_A:=\inf_{\|z\|=1}\|Az\|$, $\kappa\in\,]0,1]$, $\gamma\in\mathbb{R}$, $g:Y\to\overline{\mathbb{R}}$ in the class $\mathcal{B}(\kappa,\gamma)$ with respect to $\bar y\in\argmin g$, $\bar x\in X$ with $A\bar x=\bar y$, and $h:=g\circ A$. Then $h\geq g(\bar y)=h(\bar x)$, so that $\bar x\in\argmin h$. For $y\in\dom h$ and $\lambda\in[0,1]$, since $A(\lambda\bar x+(1-\lambda)y)=\lambda\bar y+(1-\lambda)Ay$, inequality \eqref{eq.kgFQC} for $g$ at $Ay$ gives
\[
h(\lambda\bar x+(1-\lambda)y)\leq\kappa\lambda h(\bar x)+(1-\kappa\lambda)h(y)-\lambda\Big(1-\frac{\lambda}{2-\kappa}\Big)\frac{\kappa\gamma}{2}\|A(y-\bar x)\|^2 .
\]
Because
\[
\nu_A\|y-\bar x\|\leq\|A(y-\bar x)\|\leq\|A\|\,\|y-\bar x\| ,
\]
it follows that $h$ belongs to the class $\mathcal{B}(\kappa,\tilde\gamma)$ with respect to $\bar x$, where
\begin{equation}\label{eq.comp}
\tilde\gamma:=\begin{cases}\gamma\,\|A\|^2 & \text{if } \gamma\leq0,\\ \gamma\,\nu_A^2 & \text{if } \gamma\geq0.\end{cases}
\end{equation}
For $\gamma\geq0$, this result is given in \cite[Appendix D.3, item 1]{HinderSidfordSohoni2020} for differentiable $g$ on $\mathbb{R}^n$ and in \cite[Proposition 21(b)]{AhookhoshEtAl2026} for $A$ of full column rank and $\bar y$ in the range of $A$. The case $\gamma<0$ on $\mathbb{R}^n$ is given in \cite[Proposition 9]{KhademiLara2026}.
\end{remark}

\begin{proposition}[Composition with linear maps]\label{prop.comprad}
Let $X$ and $Y$ be nonzero normed spaces, $A:X\to Y$ linear and continuous, $\nu_A:=\inf_{\|z\|=1}\|Az\|$, $\bar x\in X$, $\bar y:=A\bar x$, $f:[0,+\infty[\,\to[0,+\infty[$ lower semicontinuous with $f(0)=0$, $g(y):=f(\|y-\bar y\|)$ for $y\in Y$ and $h:=g\circ A$. For $\kappa\in[0,1]$ with $\beta_f(\kappa)$ finite, we have $\Gamma_g(\kappa)=-2\beta_f(\kappa)$, with respect to $\bar y$, and
\begin{equation}\label{eq.Gammah}
\Gamma_h(\kappa)=\begin{cases}\|A\|^2\,\Gamma_g(\kappa) & \text{if } \Gamma_g(\kappa)<0,\\ \nu_A^2\,\Gamma_g(\kappa) & \text{if } \Gamma_g(\kappa)\geq0,\end{cases}
\end{equation}
with respect to $\bar x$. In particular, the same relation holds between $\gamma^*_h(\kappa)$ and $\gamma^*_g(\kappa)$ for $\kappa\in\,]0,1]$, and between the exact moduli of $h$ and $g$ in the class $\mathcal{A}$ when $0\leq\Gamma_g(0)$. The constants in \eqref{eq.comp} cannot be improved.
\end{proposition}
\begin{proof}
Fix $\kappa\in[0,1]$ and let $b:=b_\kappa$, with $b(0):=0$, $\beta:=\beta_f(\kappa)$ and $r_\delta:=\|A\delta\|$ for $\delta\in X$. Since $h(x)=f(\|A(x-\bar x)\|)\geq0=h(\bar x)$, we have $\bar x\in\argmin h$, and along each segment $[\bar x,y]$ the function $t\mapsto f(t\,r_{y-\bar x})$ is lower semicontinuous, so that $h$ is radially lsc with respect to $\bar x$. For $y\in X\setminus\{\bar x\}$ and $\varepsilon\in\,]0,1]$, we have $A(y+\varepsilon(\bar x-y)-\bar x)=(1-\varepsilon)A(y-\bar x)$, and with $g_y$ as in \eqref{eq.gS} we obtain
\[g_y(\kappa)=-\frac{2\,b(r_{y-\bar x})}{\|y-\bar x\|^2}.\]
Thus,
\[
\Gamma_h(\kappa)=-2\Theta,\qquad\Theta:=\sup_{\delta\in X\setminus\{0\}}\frac{b(r_\delta)}{\|\delta\|^2} .
\]
By Proposition \ref{prop.polar}(c), with $q\equiv1$ and $Y$ in place of $X$, we have $\Gamma_g(\kappa)=-2\beta$. It suffices to prove that $\Theta=\|A\|^2\beta$ if $\beta>0$ and $\Theta=\nu_A^2\beta$ if $\beta\leq0$. If $A=0$, then $\|A\|=\nu_A=0$ and $\Theta=0$, so that $\Theta=\|A\|^2\beta=\nu_A^2\beta$. Suppose that $A\neq0$. We have $\nu_A\|\delta\|\leq r_\delta\leq\|A\|\,\|\delta\|$, and for $r>0$ and $z\in X$ with $\|z\|=1$ and $Az\neq0$, the point $\delta:=\frac{r}{\|Az\|}\,z$ satisfies
\begin{equation}\label{eq.delta}
r_\delta=r\qquad\text{and}\qquad\frac{b(r_\delta)}{\|\delta\|^2}=\|Az\|^2\,\frac{b(r)}{r^2}.
\end{equation}

Case $\beta>0$. If $b(r_\delta)\leq0$, the ratio at $\delta$ is nonpositive, and if $b(r_\delta)>0$, then $r_\delta>0$ and $\|\delta\|\geq\frac{r_\delta}{\|A\|}$, so that
\[
\frac{b(r_\delta)}{\|\delta\|^2}\leq\|A\|^2\frac{b(r_\delta)}{r_\delta^2}\leq\|A\|^2\beta .
\]
Therefore $\Theta\leq\|A\|^2\beta$. Choosing in \eqref{eq.delta} $r$ with $\frac{b(r)}{r^2}$ close to $\beta$ and $z$ with $\|Az\|$ close to $\|A\|$, we obtain $\Theta\geq\|A\|^2\beta$.

Case $\beta\leq0$. Then $b\leq0$. If $r_\delta=0$, the ratio at $\delta$ is zero and $\nu_A=0$. If $r_\delta>0$ and $\nu_A>0$, then $\|\delta\|\leq\frac{r_\delta}{\nu_A}$ and
\[
\frac{b(r_\delta)}{\|\delta\|^2}\leq\nu_A^2\frac{b(r_\delta)}{r_\delta^2}\leq\nu_A^2\beta ,
\]
and if $\nu_A=0$, the ratio is nonpositive. Therefore $\Theta\leq\nu_A^2\beta$. Choosing in \eqref{eq.delta} $r$ with $\frac{b(r)}{r^2}$ close to $\beta$ and $z$ with $\|Az\|$ close to $\nu_A$, or $\delta:=z$ with $Az=0$ when such a $z$ exists, in which case the ratio is zero and $\nu_A=0$, we obtain $\Theta\geq\nu_A^2\beta$.

In both cases, $\Gamma_h(\kappa)=-2\Theta$ satisfies \eqref{eq.Gammah}. For $\kappa\in\,]0,1]$, we have $\Gamma_h(\kappa)=\kappa\gamma^*_h(\kappa)$ and $\Gamma_g(\kappa)=\kappa\gamma^*_g(\kappa)$, and since multiplication by $\kappa>0$ preserves signs, the same relation holds between $\gamma^*_h(\kappa)$ and $\gamma^*_g(\kappa)$. If $0\leq\Gamma_g(0)$, then $0\leq\Gamma_h(0)$, and Theorem \ref{thm.exato}(b), applied to $h$ and to $g$, shows that $\Gamma_h(0)$ and $\Gamma_g(0)$ are the exact moduli of $h$ and $g$ in the class $\mathcal{A}$. Finally, for $\kappa\in\,]0,1]$ and $\gamma:=\gamma^*_g(\kappa)$, this relation shows that the modulus $\tilde\gamma$ in \eqref{eq.comp} equals $\gamma^*_h(\kappa)$, which by Theorem \ref{thm.exato}(a) is the largest admissible modulus for $h$. Hence the constants $\|A\|^2$ and $\nu_A^2$ cannot be improved.
\end{proof}

The Geman--McClure loss
\[
\varphi_{\mathrm{GM}}(r):=\frac{r^2}{2(1+r^2)}
\]
is, up to normalization, the case $\alpha=-2$ of Barron's family of robust losses \cite{Barron2019}, and it appears among the standard robust losses in \cite[Section 3.1]{KLA2026}. It is increasing on $[0,+\infty[$, bounded by $\frac{1}{2}$ and satisfies $\varphi_{\mathrm{GM}}(r)=\frac{r^2}{2}+O(r^4)$ as $r\to0$, but it is not convex. The following proposition determines the exact modulus of the radial function built from it, which is negative, and compares it with the modulus of weak convexity \cite{davis2019stochastic}, which for a function $h$ is the smallest $\rho\geq0$ such that $h+\frac{\rho}{2}\|\cdot\|^2$ is convex.

\begin{proposition}[Geman--McClure loss]\label{prop.gm}
Let $X\neq\{0\}$ be a normed space, $c,\omega>0$ and $h(x):=\omega\,c^2\varphi_{\mathrm{GM}}(\|x-\bar x\|/c)$.
\begin{enumerate}[(a)]
\item For all $\kappa\in\,]0,1]$, we have $\gamma^*_h(\kappa)=-\frac{\omega\kappa}{8}$. In particular, $h$ is $(\rho,\kappa)$-weakly quasar-convex with respect to $\bar x$ if and only if $\frac{\omega\kappa}{8}\leq\rho$.
\item The function $h$ is not $\kappa$-quasar-convex with respect to $\bar x$ for any $\kappa\in\,]0,1]$.
\item On $X=\mathbb{R}^n$ with the Euclidean norm, the modulus of weak convexity of $h$ is $\frac{\omega}{4}$.
\end{enumerate}
\end{proposition}
\begin{proof}
Let $f(r):=\omega c^2\varphi_{\mathrm{GM}}(r/c)$ for $r\geq0$. The function $f$ is continuous, nonnegative and satisfies $f(0)=0$, so that $h(x)=f(\|x-\bar x\|)$ is the polar function with $q\equiv1$ and $R=+\infty$.

(a) For $r>0$, let $s:=\frac{r}{c}$ and $v:=\frac{1}{1+s^2}\in\,]0,1[$. Since $s\varphi_{\mathrm{GM}}'(s)=\frac{s^2}{(1+s^2)^2}$ and $r^2=c^2s^2$, we have
\[
\frac{rf'(r)-\kappa f(r)}{r^2}=\omega\Big(\frac{1}{(1+s^2)^2}-\frac{\kappa}{2(1+s^2)}\Big)=\omega\Big(v^2-\frac{\kappa}{2}\,v\Big).
\]
As $r$ ranges over $]0,+\infty[$, the number $v$ ranges over $]0,1[$, and the minimum of $v^2-\frac{\kappa}{2}v$ on $]0,1[$ is $-\frac{\kappa^2}{16}$, attained at $v=\frac{\kappa}{4}$. By Corollary \ref{cor.radial}(a), with $f'_-(r;-1)=-f'(r)$, the function $h$ belongs to the class $\mathcal{B}(\kappa,\gamma)$ if and only if, for all $r>0$,
\[
\frac{\kappa\gamma}{2}\leq\frac{rf'(r)-\kappa f(r)}{r^2} ,
\]
which is equivalent to $\gamma\leq-\frac{\omega\kappa}{8}$. Thus $\gamma^*_h(\kappa)=-\frac{\omega\kappa}{8}$, and, by the definition of weak quasar-convexity, $h$ is $(\rho,\kappa)$-weakly quasar-convex if and only if $-\rho\leq-\frac{\omega\kappa}{8}$.

(b) By (a), $\gamma^*_h(\kappa)<0$, so $h$ does not belong to the class $\mathcal{B}(\kappa,0)$.

(c) On $X=\mathbb{R}^n$ with the Euclidean norm, $h$ is of class $C^2$. At $x\neq\bar x$, with $r:=\|x-\bar x\|$, the eigenvalues of the Hessian of $h$ are $f''(r)=\omega\,\varphi_{\mathrm{GM}}''(r/c)$ and, if $n\geq2$, $\frac{f'(r)}{r}\geq0$, where
\[
\varphi_{\mathrm{GM}}''(s)=\frac{1-3s^2}{(1+s^2)^3}
\]
has minimum $-\frac{1}{4}$ at $s=1$. Since $\nabla^2h(\bar x)=\omega I$, the minimum over $\mathbb{R}^n$ of the smallest eigenvalue of the Hessian of $h$ is $-\frac{\omega}{4}$, attained when $\|x-\bar x\|=c$. Hence the modulus of weak convexity of $h$ is $\frac{\omega}{4}$.
\end{proof}

\begin{figure}[ht]
\centering
\definecolor{gmAbaixo}{HTML}{257DE0}%
\definecolor{gmAcima}{HTML}{F47230}%
\definecolor{gmAcimaEsc}{HTML}{A33A0B}%
\begin{tikzpicture}
\begin{axis}[
  width=0.8\linewidth, height=0.55\linewidth,
  xmin=0, xmax=6, ymin=0, ymax=5.5,
  xtick={0,1,2,3,4,5,6},
  ytick={0,1,2,3,4,5},
  xlabel={$r$},
  ylabel={$G_\gamma(r)$},
  axis lines*=left,
  tick align=outside,
  grid=major,
  grid style={gray!20, line width=0.3pt},
  legend columns=4,
  legend cell align=left,
  legend style={at={(0.5,1.03)}, anchor=south, draw=none, font=\small,
    /tikz/every even column/.append style={column sep=1em}},
  every axis plot/.append style={line width=1.2pt, no markers, samples=241, domain=0:6},
]
\addplot[gmAbaixo, dashed] {4*x/(1+x^2)+0.75*x};
\addlegendentry{$\gamma=-1.5$}
\addplot[black, solid, line width=1.6pt] {4*x/(1+x^2)+0.5*x};
\addlegendentry{$\gamma=-1$}
\addplot[gmAcima, dash dot] {4*x/(1+x^2)+0.25*x};
\addlegendentry{$\gamma=-0.5$}
\addplot[gmAcimaEsc, densely dotted] {4*x/(1+x^2)};
\addlegendentry{$\gamma=0$}
\addplot[black, only marks, mark=*, mark size=2pt, forget plot] coordinates {(1.7320508,2.5980762)};
\end{axis}
\end{tikzpicture}
\caption{Illustration of Proposition \ref{prop.gm}(a) with $X=\mathbb{R}$, $\bar x=0$, $\omega=8$ and $c=\kappa=1$, for which $\gamma^*_h(1)=-1$. By Theorem \ref{thm.geo}(c), $h$ belongs to the class $\mathcal{B}(1,\gamma)$ if and only if $G_\gamma(r):=\hat h(r)/r=\frac{4r}{1+r^2}-\frac{\gamma}{2}r$ is nondecreasing on $]0,+\infty[$, which holds for $\gamma\leq-1$ and fails for $\gamma>-1$. The dot marks $r=\sqrt{3}$, where the derivative of $G_{-1}$ vanishes.}\label{fig.gm}
\end{figure}
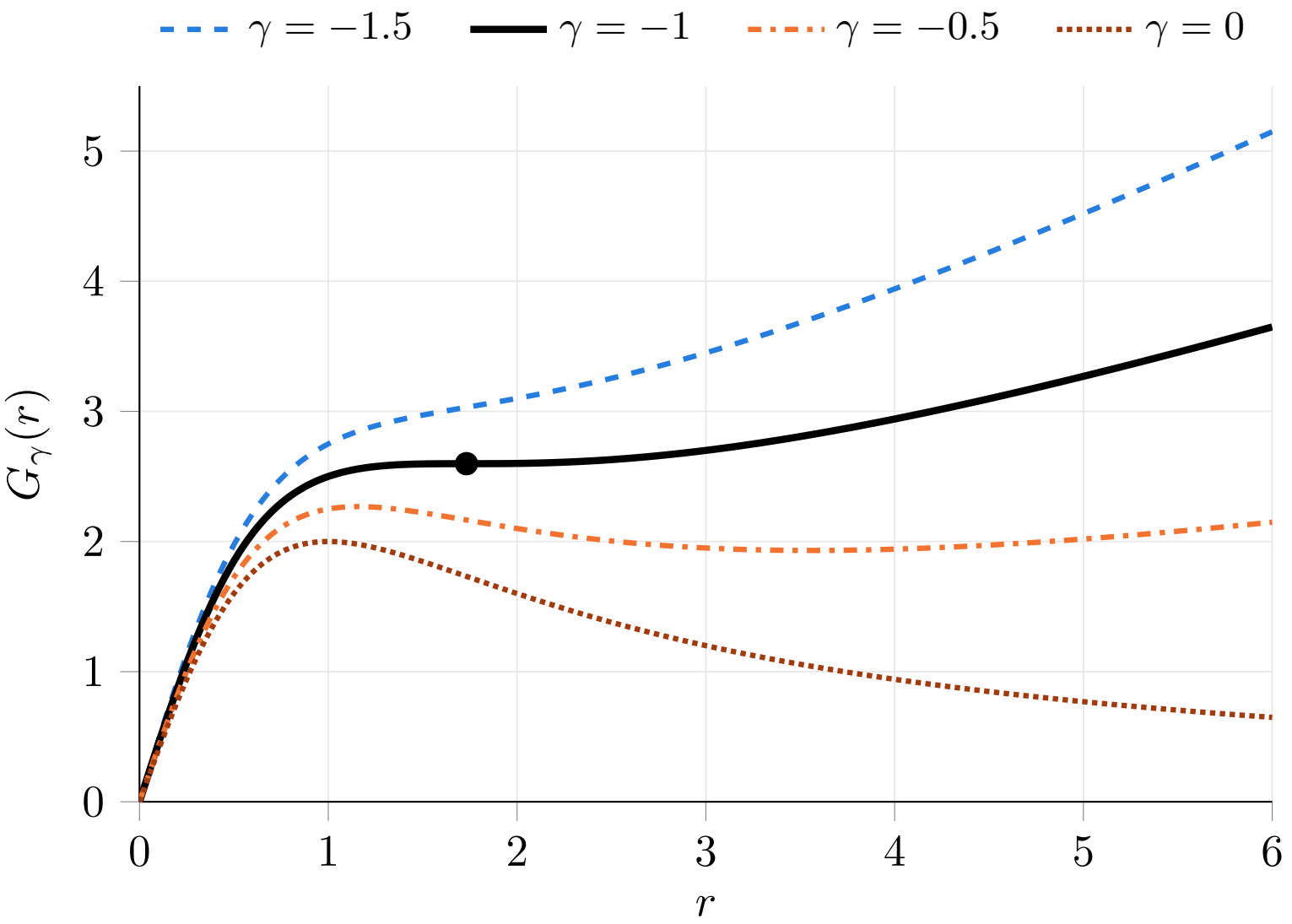

On Hilbert spaces, every $\rho$-weakly convex function with minimizer $\bar x$ is $(\rho,1)$-weakly quasar-convex with respect to $\bar x$, since for $\kappa=1$ and $\gamma=-\rho$ inequality \eqref{eq.kgFQC} is the convexity inequality of $x\mapsto h(x)+\frac{\rho}{2}\|x\|^2$ for the pair of points $\bar x$ and $y$. Thus, on $\mathbb{R}^n$, weak convexity gives $\rho=\frac{\omega}{4}$, whereas the smallest $\rho$ in Proposition \ref{prop.gm}(a) is $\frac{\omega\kappa}{8}$, which equals $\frac{\omega}{8}$ for $\kappa=1$ and decreases linearly to zero as $\kappa\downarrow0$. The moduli do not depend on the scale $c$. Figure \ref{fig.gm} illustrates Proposition \ref{prop.gm}(a) with $\kappa=1$ by means of Theorem \ref{thm.geo}(c).

The following example shows that the concavity in Proposition \ref{prop.kappa}(a) can be strict.

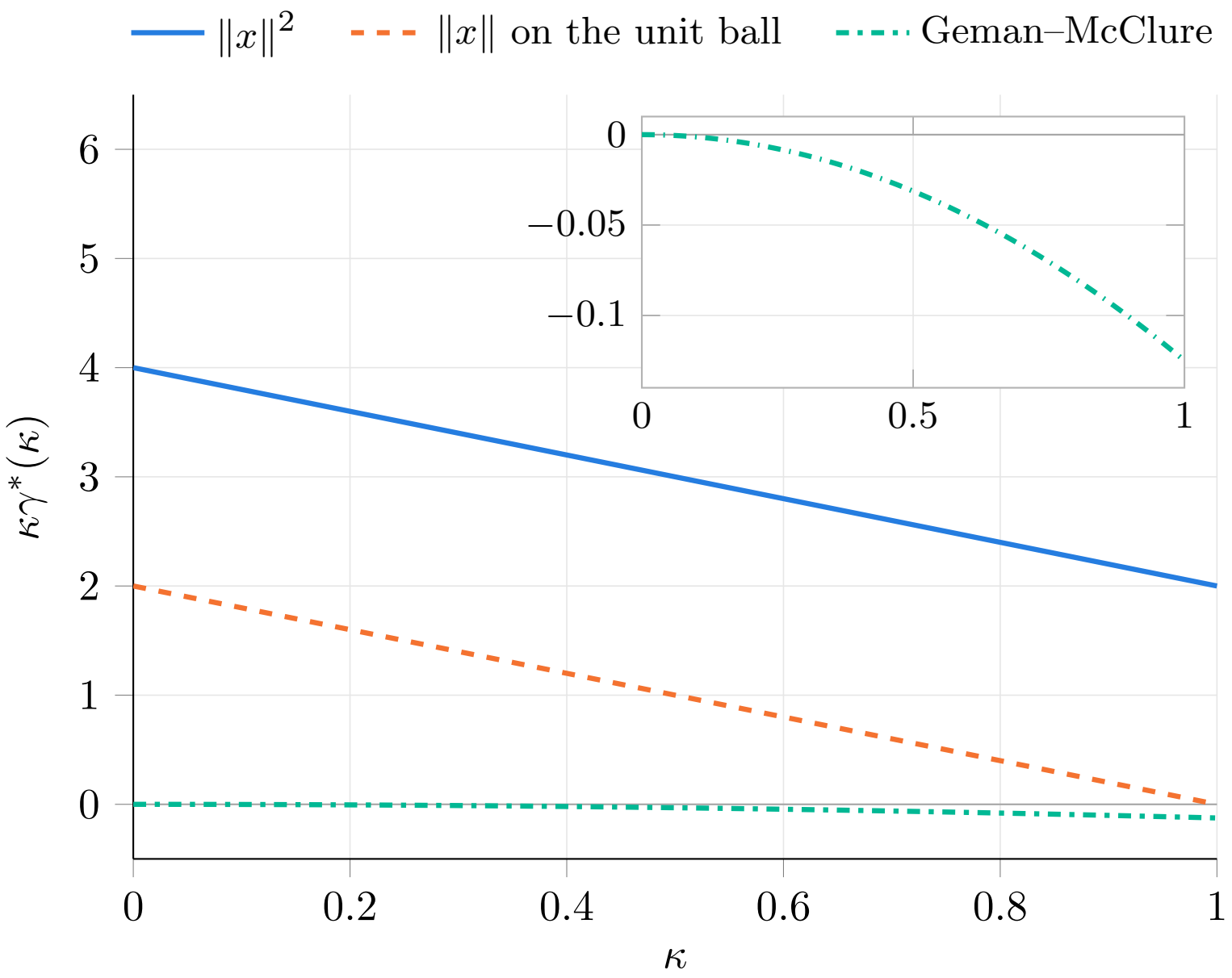
\begin{figure}[ht]
\centering
\definecolor{serieA}{HTML}{257DE0}%
\definecolor{serieB}{HTML}{F47230}%
\definecolor{serieC}{HTML}{00B894}%
\begin{tikzpicture}
\begin{axis}[
  name=main,
  width=0.8\linewidth, height=0.6\linewidth,
  xmin=0, xmax=1, ymin=-0.5, ymax=6.5,
  xtick={0,0.2,0.4,0.6,0.8,1},
  ytick={0,1,2,3,4,5,6},
  xticklabel style={/pgf/number format/fixed},
  xlabel={$\kappa$},
  ylabel={$\kappa\gamma^*(\kappa)$},
  axis lines*=left,
  tick align=outside,
  grid=major,
  grid style={gray!20, line width=0.3pt},
  legend columns=3,
  legend cell align=left,
  legend style={at={(0.5,1.03)}, anchor=south, draw=none, font=\small,
    /tikz/every even column/.append style={column sep=1em}},
  every axis plot/.append style={line width=1.2pt, no markers, samples=101, domain=0:1},
]
\draw[gray!70, line width=0.4pt] (axis cs:0,0) -- (axis cs:1,0);
\addplot[serieA, solid, samples=2] {4-2*x};
\addlegendentry{$\|x\|^2$}
\addplot[serieB, dashed, samples=2] {2-2*x};
\addlegendentry{$\|x\|$ on the unit ball}
\addplot[serieC, dash dot] {-x^2/8};
\addlegendentry{Geman--McClure}
\coordinate (insetpos) at (axis cs:0.97,6.3);
\end{axis}
% zoom da curva de Geman--McClure
\begin{axis}[
  at={(insetpos)}, anchor=north east,
  scale only axis, width=0.34\linewidth, height=0.17\linewidth,
  xmin=0, xmax=1, ymin=-0.14, ymax=0.01,
  xtick={0,0.5,1}, ytick={0,-0.05,-0.1},
  scaled y ticks=false,
  xticklabel style={/pgf/number format/fixed},
  yticklabel style={/pgf/number format/fixed, /pgf/number format/precision=2},
  tick label style={font=\scriptsize},
  tick align=inside,
  axis background/.style={fill=white},
  axis line style={gray!60},
  grid=major,
  grid style={gray!20, line width=0.3pt},
]
\draw[gray!70, line width=0.4pt] (axis cs:0,0) -- (axis cs:1,0);
\addplot[serieC, dash dot, line width=1.2pt, no markers, samples=101, domain=0:1] {-x^2/8};
\end{axis}
\end{tikzpicture}
\caption{The function $\kappa\mapsto\kappa\gamma^*(\kappa)$ for the three functions of Example \ref{ex.concav}: $4-2\kappa$ for $h_1$, $2-2\kappa$ for $h_2$ and $-\kappa^2/8$ for the Geman--McClure loss $h_3$ with $\omega=1$. The values at $\kappa=0$ are the exact moduli $\gamma^*_{\mathcal{A}}$. The inset shows the Geman--McClure curve with a magnified vertical scale.}\label{fig.concav}
\end{figure}

\begin{example}\label{ex.concav}
Let $X=\mathbb{R}$, $\bar x=0$ and $h_1(x):=x^2$ for $x\in\mathbb{R}$. This function is positively homogeneous of degree $\alpha=2$ with respect to $0$ and $m_{h_1}=1$. By Remark \ref{rem.homog}(i),
\[
\kappa\gamma^*_{h_1}(\kappa)=2(2-\kappa)=4-2\kappa, \qquad \kappa\in\,]0,1].
\]

Let $h_2(x):=|x|$ for $|x|\leq1$ and $h_2(x):=+\infty$ for $|x|>1$. In this case $\alpha=1$, and Remark \ref{rem.homog}(ii) with radius $1$ gives $m_{h_2}=1$. By item (i) of the same remark, we obtain
\[
\kappa\gamma^*_{h_2}(\kappa)=2(1-\kappa)=2-2\kappa, \qquad \kappa\in\,]0,1].
\]

Let $h_3(x):=\omega c^2\varphi_{\mathrm{GM}}(x/c)$ for $x\in\mathbb{R}$, which is the function of Proposition \ref{prop.gm} with $X=\mathbb{R}$ and $\bar x=0$. By item (a) of this proposition,
\[
\kappa\gamma^*_{h_3}(\kappa)=-\frac{\omega}{8}\kappa^2, \qquad \kappa\in\,]0,1].
\]

The first two expressions are affine in $\kappa$ and the third one is strictly concave. Their values at $\kappa=0$, equal to $4$, $2$ and $0$, are the exact moduli $\gamma^*_{\mathcal{A}}$ of $h_1$, $h_2$ and $h_3$, according to Proposition \ref{prop.kappa}(b). The three functions are shown in Figure \ref{fig.concav}.
\end{example}

\section{Conclusions}\label{sec.conclusions}

Theorem \ref{thm.radial} and Proposition \ref{prop.A} reduce membership in the classes $\mathcal{B}$ and $\mathcal{A}$, respectively, to a first-order condition along the rays, from which Theorem \ref{thm.exato} determines the exact moduli. These results hold on normed spaces for functions that are only assumed to be lower semicontinuous along these rays, and in the class $\mathcal{B}$ they hold for moduli of any sign. For lower semicontinuous functions on Banach spaces, the condition can also be written with subgradients. The same analysis yields a global optimality criterion and the optimal constants for quadratic growth, error bounds, the Polyak--{\L}ojasiewicz inequality and the inclusions between the classes. The function $\kappa\mapsto\kappa\gamma^*_h(\kappa)$ is concave, and whenever $h$ belongs to a class $\mathcal{B}(\kappa_1,\gamma_1)$ it converges to $\gamma^*_{\mathcal{A}}$ as $\kappa\downarrow0$, so that the class $\mathcal{A}$ is the endpoint $\kappa=0$ of a single family. When the sublevel sets shrink to the minimizer, the moduli on these sets tend to values given by the second derivative. For polar functions and for compositions of radial functions with linear maps, the exact modulus reduces to a problem in one variable, as illustrated by the nonconvex Geman--McClure loss, and for positively homogeneous functions it is given by the infimum of $\frac{h(y)}{\|y-\bar x\|^2}$. The examples show that radial lower semicontinuity is strictly weaker than lower semicontinuity, that the characterization with the Fréchet subdifferential fails on $\ell^1$, that the exponent in the criterion is optimal and that the assumption on the sublevel sets cannot be removed.

We point out two directions for future work.
\begin{enumerate}[(i)]
\item Applying the exact moduli to the analysis of first-order and proximal point methods for sums of robust losses composed with linear maps. When the residuals do not vanish at a common point, the minimizer is no longer known, and quasar-convexity with respect to it must be established by other means.
\item Obtaining tight convergence rates for the gradient method in these classes from the optimal constant of Proposition \ref{prop.pl}.
\end{enumerate}

\backmatter

\section*{Declarations}

\bmhead{Funding} J.C. Huaccha Neyra was partially supported by the São Paulo Research Foundation (FAPESP), grant \#2025/25292-1.

\bmhead{Conflict of interest} The authors have no competing interests to declare that are relevant to the content of this article.

\bmhead{Ethics approval and consent to participate} Not applicable.

\bmhead{Consent for publication} Not applicable.

\bmhead{Data availability} Not applicable.

\bmhead{Materials availability} Not applicable.

\bmhead{Code availability} Not applicable.

\bmhead{Author contribution} All authors contributed equally to this work.

\urlstyle{rm}

\end{document}